\documentclass[11pt]{paper}

\usepackage{amssymb,amsfonts,amsthm,amsmath}

\usepackage{mathrsfs} 

\usepackage{graphicx, verbatim}
\usepackage{xcolor}

\usepackage[a4paper, hmargin=3cm, vmargin={4cm, 4cm}]{geometry}
\usepackage{fancyhdr}

\newtheorem{theorem}{Theorem}
\newtheorem{lemma}{Lemma}

\newtheorem{proposition}{Proposition}
\newtheorem{corollary}{Corollary}

\newtheorem{claim}{Claim}

\numberwithin{equation}{section}
\renewcommand{\Re}{\mathop{\rm Re}}

\def\done{{1\hskip-2.5pt{\rm l}}}

\newcommand{\card}{\operatorname{card}}

\newcommand{\bR}{\mathbb R}
\newcommand{\bC}{\mathbb C}
\newcommand{\bZ}{\mathbb Z}
\newcommand{\bD}{\mathbb D}
\newcommand{\bT}{\mathbb T}

\newcommand{\bP}{\mathbb P}

\newcommand{\bE}{\mathbb E}

\newcommand{\la}{\lambda}
\newcommand{\eps}{\varepsilon}

\newcommand{\Ifar}{I_{R, \, \mathrm{far}}}
\newcommand{\Vnear}{V_{\mathrm{near}}}
\newcommand{\Jfar}{J_{\mathrm{far}}}

\newcommand{\dist}{\operatorname{dist}}
\newcommand{\Var}{\operatorname{Var}}

\newcommand{\re}{\operatorname{Re}}
\newcommand{\im}{\operatorname{Im}}

\begin{document}

\title{The Bargmann--Fock excess for the randomly perturbed lattice}
\author{Alexander Borichev \and Mikhail Sodin}

\maketitle

\begin{abstract}
A classical theorem of Perelomov states that the square lattice $\bZ^2$, with one point removed, is a uniqueness set for the Bargmann--Fock space, while removing two points from $\bZ^2$ produces the zero set of a non-zero Bargmann--Fock function.

We consider the same question for the random point process obtained by perturbing the points of $\bZ^2$ by independent complex Gaussian variables with variance $b^2$. We show that the Bargmann--Fock excess of this process almost surely equals 
$1$ for $0<b<1/\sqrt{\pi}$, and equals $\ell$ for $\ell/(2\,\sqrt{\pi}) \le b< (\ell+1)/(2\,\sqrt{\pi})$, $\ell\ge 2$.

The proof combines tools from the theory of entire functions with 
methods developed for random energy model with logarithmically correlated potential.
\end{abstract}

\section{Introduction and the statement of the main result} \label{section1} 

Let $B$ denote the Bargmann--Fock Hilbert space of entire functions endowed with the scalar product
\[
\langle F,G\rangle_B=\int_{\bC}F(z)\overline{G(z)}e^{-\pi|z|^2}\,{\rm d}m(z).
\]
We say that the discrete set $\Lambda\subset\bC$ is a uniqueness set (for $B$) if $F\in B$, $F|_\Lambda=0$ implies that $F=0$. Otherwise, we call $\Lambda$ a non-uniqueness set. In the latter case, there exists $F\in B\setminus\{0\}$ such that $F|_\Lambda=0$. Note that
replacing finitely many points of $\Lambda$ by the same number of other points does not change 
the uniqueness/non-uniqueness property.
Indeed, if $\la\in\Lambda$, $\la'\in \bC\setminus\Lambda$, and
$F\in B\setminus\{0\}$, $F|_\Lambda=0$, then the entire function
$F(z)(z-\la')/(z-\la)$ is a non-zero function in $B$, vanishing on 
$(\Lambda\setminus\{\la\})\cup\{\la'\}$.
Also note that, in striking contrast to three other Hilbert spaces of analytic functions (the Paley--Wiener, Hardy, and Bergman spaces), uniqueness sets in the Bargmann--Fock space are still quite poorly understood.

For $m\in\bZ$, we say that $\Lambda$ has excess $m$ if removing any $m$ points from $\Lambda$ gives a uniqueness set, while removing any $m+1$ points gives a non-uniqueness set (by removing a negative number of points, we mean adding that many points to $\Lambda$). We denote by $E(\Lambda)$ the excess of $\Lambda$. The excess might be infinite: $E(\Lambda)=+\infty$ if $\Lambda$ remains a uniqueness set after removing any finite number of points, and $E(\Lambda)=-\infty$ if $\Lambda$ remains a non-uniqueness set after adding any finite number of points.

It is worth mentioning that there are two other ways to express the condition $E(\Lambda)=m$.

\medskip
\noindent 1. The Bargmann--Fock space has the reproducing kernel
\[
k_\lambda(z)=e^{\pi z\bar\lambda},
\]
that is, for any $F\in B$, $F(\lambda)=\langle F,k_\lambda\rangle_B$. The functions $k_\lambda$ are called coherent states \cite{Perelomov-book,Neretin-book}. Thus, $E(\Lambda)=0$ if and only if the system of coherent states $\{k_\lambda:\lambda\in\Lambda\}$ is complete and minimal in $B$. Similarly, $E(\Lambda)=m$ if and only if the system $\{k_\lambda:\lambda\in\Lambda\}$ becomes complete and minimal after removing any $m$ points.

\medskip
\noindent 2. The Segal--Bargmann transform
\[
(Sf)(z)=2^{1/4}e^{-\pi z^2/2}\int_{\bR}f(t)e^{2\pi tz-\pi t^2}\,{\rm d}t
\]
defines a unitary map $S:L^2(\bR)\to B$. The inverse $S^{-1}$ maps $k_\lambda$ to the function
\[
h_\lambda(t)=2^{1/4}e^{-\pi t^2+2\pi t\bar\lambda-\frac\pi2\bar\lambda^2}.
\]
Introducing the normalized Gaussian
$ g_0(t)=2^{1/4}e^{-\pi t^2} $,
one gets
\[
h_\lambda(t)=e^{\frac\pi2|\lambda|^2}e^{\pi {\rm i}\alpha\beta}(M_{-\beta}T_\alpha g_0)(t),\qquad \lambda=\alpha+{\rm i}\beta,
\]
where $(T_\alpha f)(t)=f(t-\alpha)$ and $(M_\beta f)(t)=e^{2\pi {\rm i}\beta t}f(t)$ denote translation and modulation, respectively, of $f\in L^2(\bR)$. Thus, $E(\Lambda)=0$ if and only if the Gabor system of translated and modulated Gaussians
\[
G(\Lambda)=\big\{e^{-2\pi {\rm i}\beta t}e^{-\pi(t-\alpha)^2}:\lambda=\alpha+{\rm i}\beta\in\Lambda\big\}
\]
is complete and minimal in $L^2(\bR)$. More generally, $E(\Lambda)=m$ if and only if the corresponding Gabor system becomes complete and minimal after removing
$m$ points from $\Lambda$.
 
\medskip
Our point of departure is a classical result of Perelomov \cite{Per}. Extending the results of von Neumann \cite{vN} and of Bargmann--Butera--Girardello--Klauder \cite{BBGK}, he showed that $E(\bZ^2)=1$.

We study the random point process $\Lambda(b)$ obtained by perturbing the points of $\bZ^2$ by independent complex Gaussians with variance $b^2$, i.e.,
\[
\Lambda(b)=\{\la +\xi_\la\colon \la\in\bZ^2\},
\]
where $\{\xi_\la\colon \la\in\bZ^2\}$ are independent complex Gaussians with variance $b^2$.

Set
\[
d(b)=\begin{cases}
1+\pi b^2,&0<b\le 1/\sqrt\pi,\\
2\sqrt\pi\,b,&b\ge 1/\sqrt\pi.
\end{cases}
\]

\begin{theorem}\label{thm:main}
For $b>0$, almost surely,
$ E(\Lambda (b))
=\lfloor d(b)\rfloor $.
\end{theorem}
\noindent In other words, almost surely,
\[
E(\Lambda(b))=\begin{cases}
1,&0<b<1/\sqrt\pi,\\
\ell,&\dfrac{\ell}{2\sqrt\pi}\le b<\dfrac{\ell+1}{2\sqrt\pi},\qquad \ell\ge2.
\end{cases}
\]
In particular, for small $b$, the excess remains the same as it was for $\bZ^2$, while for large $b$ it grows proportionally to $b$.
As we shall see, the change from quadratic to linear dependence of $d(b)$ on $b$ at $b=1/\sqrt{\pi}$ reflects the freezing transition 
familiar from the random energy models with logarithmically correlated potentials.

\medskip
\noindent\textit{The proof digest.} The proof of Theorem~\ref{thm:main} is somewhat involved and is based on a combination of tools from complex analysis and probability (in particular, log-correlated fields). It is instructive to start by recalling how the proof of Perelomov's theorem works.

Let $\sigma(z)$ be the classical Weierstrass $\sigma$-function related to the square lattice 
$\bZ^2$ \cite[Ch.~III, \S 3]{Akhiezer}. It is an entire function of order 2 with simple zeros at $\bZ^2$. The property important to us is the double periodicity of the function
\[
z\mapsto |\sigma(z)|^2e^{-\pi|z|^2}
\]
(the periods are $1$ and ${\rm i}$). This immediately shows that removing two points from $\bZ^2$ produces the zero set of a function in $B$; namely, for $\la_1\ne\la_2\in\bZ^2$,
\[
\frac{\sigma(z)}{(z-\la_1)(z-\la_2)}\in B.
\]
Indeed, by the double periodicity of $|\sigma(z)|^2e^{-\pi|z|^2}$, we have
\[
\int_{\bC}\frac{|\sigma(z)|^2}{|(z-\la_1)(z-\la_2)|^2}e^{-\pi|z|^2}\, {\rm d}m(z)
\lesssim\int_{\bC}\frac{{\rm d}m(z)}{1+|z|^4}<\infty.
\]
A similar computation shows that $\sigma(z)/(z-\lambda)$ does not belong to $B$ for any $\lambda\in\bZ^2$.

The other part of Perelomov's theorem is also not difficult. Suppose $F\in B$ and $F|_{\bZ^2\setminus\{0\}}=0$. Then $F(z)=\sigma(z)H(z)/z$, where $H$ is an entire function,
and
\[
|F(w)|=|\langle F,k_w\rangle_B|\le \|F\|_B\|k_w\|_B=Ce^{\frac\pi2|w|^2}\|F\|_B,
\]
whence
\[
|H(w)|\lesssim |w|\|F\|_B\frac{e^{\frac\pi2|w|^2}}{|\sigma(w)|}.
\]
Then, by double periodicity of $|\sigma(w)|e^{-\pi|w|^2/2}$,
\[
|H(w)|\lesssim 1+|w|, \qquad \dist(w, \bZ^2\setminus\{0\}) \ge c_0>0,
\]
and by the maximum principle, this bound extends to the whole $\bC$. Hence, the function $H$ is linear, and therefore,
\[
|F(z)|\gtrsim\frac{|\sigma(z)|}{|z|}
\]
outside a sufficiently large disk (unless $F$ is the zero function). 
This would yield that $\sigma$ with one zero removed belongs to $B$, which is a contradiction. This argument will be implicitly present in the background of our proof of Theorem~\ref{thm:main}.

\medskip
Now, we describe the main steps in the proof of Theorem~\ref{thm:main}.

\smallskip\noindent 1. First, we show that the excess $E(\Lambda (b))$ is finite and,
moreover, that \[ 1 \le E(\Lambda (b)) \le 1 + 2\pi b^2. \]
The lower bound $  E(\Lambda (b))  \ge 1 $ follows from a careful application of 
Jensen's formula (Lem\-ma~\ref{lem:uniqueness-one-removed}). 

For the upper bound, we define a canonical entire function
$F_\Lambda$ whose zero set is $\Lambda=\Lambda (b)$, letting
\[
F_\Lambda(z) = \sigma(z) \frac{z-\xi_0}{z}h(z),
\]
where\footnote{
Here and elsewhere, $\prod_\lambda'$ 
denotes the product $\prod_{\lambda\in\bZ^2\setminus\{0\}}$, and $\sum_\lambda'$ denotes the sum $\sum_{\lambda\in\bZ^2\setminus\{0\}}$.
}
\[
h(z) = 
\prod\nolimits_\la' \frac{z-\la-\xi_\la}{z-\la} \cdot
\frac{\la - \xi_\la}{\la}
\]
is a random meromorphic function with zeros at $\Lambda\setminus\{\xi_0\}$ and poles at $\bZ^2\setminus\{0\}$.
We denote by $F_{\Lambda, d}$ the function $F_\Lambda$ with $d$ zeros removed; i.e., 
\[
F_{\Lambda, d} (z) = \frac{F_\Lambda (z)}{(z-\la_1)\cdot \ldots \cdot (z-\lambda_d)},
\quad \la_1, \ldots , \la_d\in\Lambda.
\]
Then 
\[
\int_\bC \bE\bigl[ |F_{\Lambda, d}(z)|^2\bigr] e^{-\pi |z|^2}\, {\rm d}m(z)
\]
is equi-convergent with 
\[
\int_\bC \bE\bigl[ |h(z)|^2\bigr] |\sigma (z)|^2 e^{-\pi |z|^2}\, 
\frac{{\rm d}m(z)}{(1+|z|^2)^d},
\]
and the latter integral is finite provided that $d > 1+2\pi b^2$
(Lemmata~\ref{lem:upper-excess} and~\ref{lemma:h1}).

\smallskip\noindent 2. To compute the excess $E(\Lambda (b))$, we need to
accurately estimate the random meromorphic function $h$.
We have
\[
\log |h(z)| = 
\sum\nolimits_\la' \Bigl[  \log\Bigl| 1 - \frac{\xi_\la}{z-\la} \Bigr| 
+  \log\Bigl| 1 - \frac{\xi_\la}\la \Bigr| 
\Bigr].
\] 
Linearizing in $\{\xi_\la\colon \la\in\bZ^2\setminus\{0\}\}$, one might hope for the approximation
\[
\log |h(z)| \approx - \Re I (z), \qquad {\rm dist\,}(z, \bZ^2)\ge c_0>0,
\]
where 
\[
I(z) = 
\sum\nolimits_\la' \xi_\la \Bigl( \frac1{z-\la} + \frac1\la \Bigr)
\]
is a random sum of simple fractions with poles at $\bZ^2\setminus\{0\}$ and IID Gaussian residues 
$\xi_\la\sim N_\bC (0, b^2)$, $\la\in\bZ^2\setminus\{0\}$. This approximation is too naive to be true.
To make it rigorous, we introduce a truncated Gaussian field $\Ifar$ and a 
local potential $\Vnear$. For $|z|\gg 1$, 
we define the cut-off $\rho (z) = \log^2 |z|$ and set
\begin{align*}
\Ifar (z) &= \Re
\Bigl[ \sum\nolimits_{|z-\la|>\rho (z)}' \xi_\la \Bigl( \frac1{z-\la} + \frac1\la \Bigr)\Bigr] \\
\Vnear (z) &= \sum\nolimits_{|z-\la|\le \rho (z)}
\log\Bigl| 1 - \frac{\xi_\la}{z-\la} \Bigr|.
\end{align*}
In Lemma~\ref{lemma:representation}, we show that, almost surely, 
\[
\log |h(z)| = - \Ifar (z) + \Vnear (z) + O_{c_0}(1),
\]
uniformly as $z\to\infty$, $\dist(z, \bZ^2)\ge c_0$.
A pleasant feature of this decomposition is that $\Ifar (z)$ and
$\Vnear (z)$ are independent for each fixed $z$. 

\smallskip\noindent 3. In the random setting, it is often easier to prove
almost sure convergence or divergence of sums than of integrals (in our case, the
integral defining $\| F \|^2_B$). Thus, we need a sampling result for the Bargmann--Fock space.
We set $\Gamma = (\bZ^2+\tfrac12) \cup (\bZ^2 + \tfrac{\rm i}2)$.
In Lemma~\ref{lem:sampling} (which is essentially a special case of results proven 
by Lyubarskii~\cite{Lyub} and Seip and Wallsten~\cite{SW}) we show that
\begin{itemize}
\item[\rm (a)] Suppose $F\in B$. Then
\[
\sum_{\gamma\in\Gamma}|F(\gamma)|^2e^{-\pi|\gamma|^2}<\infty. 
\]
\item[\rm (b)] Suppose an entire function $F$ satisfies
\[
|F(z)|\le O(|z|^A)e^{\frac\pi2|z|^2},\qquad z\to\infty,
\]
with some $A<\infty$. Suppose that the series above converges. 
Then $F\in B$.
\end{itemize}
Thus, we are after the minimal $d\ge 1$ such that 
\[
\sum_{\gamma\in\Gamma} 
|\gamma|^{-2d} e^{2(-\Ifar (\gamma) + \Vnear (\gamma))} < \infty.
\]

\smallskip\noindent 4. To simplify writing, we allow $\Gamma$ to be one of the 
shifted lattices $\bZ^2 + \tfrac12$, $\bZ^2 + \tfrac{{\rm i}}2$. 
Given a large integer $N$, take any disk $\mathscr D_N = D(a, e^N)$ with  
$e^N < |a| < e^{N+1}$ and $\dist (\mathscr D_N, 0) > e^{N-1}$, set
$\Gamma_N=\Gamma \cap \mathscr D_N$, and introduce the partition function
\[
S_N(b) = \sum_{\gamma\in\Gamma_N} e^{2(-\Ifar (\gamma) + \Vnear (\gamma))}.
\]
Thus, we are after the minimal integer $d\ge 1$ such that
\[
\sum\nolimits_N e^{-2dN} S_N(b) < \infty
\]
(for convergence, by covering the corresponding annuli with finitely many disks
$\mathscr D$; for divergence, by selecting disjoint disks $\mathscr D$),
and the question boils down to finding the asymptotics of $\log S_N(b)$. 
The Gaussian random field $\Ifar$ has {\em logarithmic correlations}, while, as
we shall see, the potential $\Vnear$ is negligible comparing with $\Ifar$. 
This allows us to treat $S_N(b)$ as a version of the Derrida random energy
model with log-correlated potential, which was intensively studied 
by physicists and mathematicians, starting with the pioneering
work Derrida--Spohn~\cite{DS}, and then by Carpentier and Le Doussal~\cite{CLD},
Fyodorov and Bouchaud~\cite{FB}; by no means is this list complete.

In Proposition~\ref{prop:exp-sum}, we show that, for every $0<\eps<1$,
\[
\bP\bigl(\log S_N(b)>(2d(b)+\varepsilon)N\bigr)\le e^{-c\varepsilon^2N}, 
\]
and
\[
\bP\bigl(\log S_N(b)<(2d(b)-\varepsilon)N\bigr)\to0,\qquad N\to\infty,
\]
with the same $d(b)$ as in Theorem~\ref{thm:main}. This settles Theorem~\ref{thm:main}
for those $b$ for which $d(b)$ is not an integer. We also show that, for $b\ge 1/\sqrt{\pi}$,
a.s., there exists a sequence of integers $(N_j)\uparrow \infty$ such that
\[
\log S_N(b)\ge 2d(b)N+\sqrt N,  \qquad N\in(N_j),
\]
which settles the remaining cases and finishes off the proof of Theorem~\ref{thm:main}.

\smallskip\noindent 5. Proposition~\ref{prop:exp-sum} is probably the most
technical part of this work. To explain the idea of its proof, we decompose
the Gaussian field $\Ifar$ as follows:
\[
\Ifar(\gamma)=\mathcal J_N(\gamma)+\mathcal J_N^0+{\rm error\ terms},
\]
where
\[
\mathcal J_N(\gamma)=\Re  \mathop{\sum\nolimits'}_{r_N<|\la-\gamma|\le e^N}
\frac{\xi_\la}{\gamma-\la},
\qquad
\mathcal J_N^0=\Re   \mathop{\sum\nolimits'}_{|\la|\le 10e^N} \frac{\xi_\la}{\la},
\]
with $r_N\simeq N^2$. The variance of the Gaussian random variable
$\mathcal J_N^0$ is $\pi b^2N+O(1)$, while that of the Gaussian field
$\mathcal J_N(\gamma)$ is $\pi b^2N+O(\log N)$.

The upper bound in Proposition~\ref{prop:exp-sum} follows by estimating
fractional moments of the random exponential sum. To prove the lower bounds,
we decompose the field $\mathcal J_N$ by scales, putting
\[
L_k(\gamma)=\Re  \mathop{\sum\nolimits'}_{e^{k-1}<|\la-\gamma|\le e^k}
\frac{\xi_\la}{\gamma-\la}.
\]
For each fixed $\gamma$, the random variables $L_k(\gamma)$ are independent
centered Gaussians with variances $\pi b^2+O(e^{-k})$. On the other hand,
the random variables $L_k(\gamma)$ and $L_k(\gamma')$ are strongly correlated
when $e^k\gg|\gamma-\gamma'|$. This feature resembles the branching structure
of a branching random walk and suggests using the method of barriers combined
with second-moment estimates and the Paley--Zygmund inequality (see, for
instance, the surveys by Arguin~\cite{Arguin} and Kistler~\cite{Kistler}).

Our main task is to show that, for any fixed $0<\mu<2$, 
with sufficiently high probability there are at least
\[
\exp\bigl[(2-\tfrac12\mu^2)N-O(\log N)\bigr]
\]
sampling points $\gamma\in\Gamma_N$ at which
\[
\mathcal J_N(\gamma)+V_{\rm near}(\gamma)
\ge \sqrt{\pi}\,b\mu N-O(\sqrt N).
\]
At the endpoint $\mu=2$, we show that, with the same high 
probability, there exists at least one sampling point 
$\gamma\in\Gamma_N$ at which
\[
\mathcal J_N(\gamma)+V_{\rm near}(\gamma)
\ge 2\sqrt{\pi}\,bN-O(\sqrt N).
\]
In either case, we arrive at the lower bound
\[
\log\sum_{\gamma\in\Gamma_N}
e^{2(\mathcal J_N(\gamma)+V_{\rm near}(\gamma))}
\ge
\bigl(2-\tfrac12\mu^2+2\sqrt{\pi}\,b\mu\bigr)N
-O(\sqrt N).
\]
Maximizing the RHS over $0<\mu\le 2$, 
we arrive at the lower bound $2d(b)N-O(\sqrt N)$, 
with the maximum attained at $\mu=2\sqrt{\pi}\,b$ for 
$b<1/\sqrt{\pi}$ and at $\mu=2$ for $b\ge 1/\sqrt{\pi}$.

Note that $b>1/\sqrt{\pi}$ corresponds to the regime in which the leading
asymptotics is determined by the maximal term in the random exponential sum,
while, for $0<b<1/\sqrt{\pi}$, sufficiently many points at which the Gaussian
field is sufficiently large contribute to the asymptotics. The intermediate
case $b=1/\sqrt{\pi}$ is critical.

Finally, the spatially constant Gaussian term $\mathcal J_N^0$, which does
not influence the leading asymptotics of $\log S_N(b)$, becomes essential
when $d(b)$ is an integer. An application of the law of the iterated logarithm
to the Gaussian sequence $(\mathcal J_N^0)$ allows us to settle these remaining
cases.

\medskip
\noindent\textit{Discussion.} 
We expect our result to be quite 
general. In particular, neither the square lattice nor the 
Gaussian distribution of the IID perturbations are essential.
Our arguments can be adapted to show that the same formula 
for the Bargmann--Fock excess holds for perturbations of 
arbitrary lattices with fundamental domains of unit area and, 
more generally, for perturbations of sufficiently regular 
configurations without lattice structure. For instance, the 
lattice $\bZ^2$ can be replaced by the zero set $Z_F$ of any 
entire function $F$ having simple zeroes and satisfying
\[
|F(z)|e^{-\frac{\pi}{2}|z|^2}
\simeq \operatorname{dist}(z,Z_F), \qquad z\in\bC.
\]
See~\cite[Section~8]{BK} for a construction of such 
configurations.

Another extension is to replace the Gaussian distribution 
of the perturbations by any symmetric distribution (i.e., 
invariant under $\xi \mapsto - \xi$) with 
subgaussian tails and with $b^2=\bE|\xi|^2$. 
If the distribution has atoms, multiple zeroes may occur, 
in which case the definition of the excess needs to be modified.

With minor modifications, our proof of 
Theorem~\ref{thm:main} also works for the spaces $B^p$, 
$0<p\le\infty$, consisting of entire functions $F$ such 
that $|F(z)|e^{-\frac{\pi}{2}|z|^2}$ belongs to 
$L^p(\bC,m)$.
For $0<p<\infty$, put
\[
d_p(b)=
\begin{cases}
\displaystyle \frac{2}{p}+\frac{p\pi b^2}{2},
    & p\sqrt{\pi}\,b\le 2,\\[2mm]
2\sqrt{\pi}\,b,
    & p\sqrt{\pi}\,b\ge 2,
\end{cases}
\]
and put $d_\infty(b)=2\sqrt{\pi}\,b$. Then, almost surely, 
the excess of $\Lambda(b)$ in $B^p$ equals the integer 
part of $d_p(b)$. 
Interestingly, for each fixed $b>0$, the excess does not 
depend on $p$ once $p\ge 2/(\sqrt{\pi}\,b)$.

Since the proof of Theorem~\ref{thm:main} is already 
sufficiently long, we decided not to pursue those matters here.

\medskip
\noindent\textit{Previous work.} In \cite{CLP}, Chistyakov, Lyubarskii, and Pastur studied completeness of coherent states in the Bargmann--Fock space generated by two point processes: random perturbations of a lattice with a fundamental cell of area $\kappa$ (they considered quite general perturbations) and the Poisson point process with intensity $\kappa^{-1}$. In both cases, they proved completeness for $\kappa<1$ and incompleteness for $\kappa>1$. However, the methods they used do not allow one to study random perturbations for $\kappa=1$.
This paper also contains discussion of relation of the completeness problem with 
the spectral analysis of the Schr\"odinger operator with a constant magnetic field and with a random potential,
which appears in the condensed matter physics, and references to previous results.

A similar question can be asked for random point processes on the real axis and the Paley--Wiener space $PW$ of the entire functions $F$ whose Fourier transform is supported on $[-\pi,\pi]$,
\[
F(z)=\frac1{2\pi}\int_{-\pi}^{\pi}f(t)e^{-itz}\,{\rm d}t.
\]
In this setting, the system
\[
\left\{\frac{\sin\pi(n-z)}{\pi(n-z)}:n\in\bZ\right\}
\]
is an orthonormal basis for $PW$; thus, the excess of the arithmetic progression $\bZ$ equals $0$. In \cite{CL}, Chistyakov and Lyubarskii showed, among other things, that for a wide class of IID perturbations $(\xi_n)$, including real Gaussian ones, the set $\{n+\xi_n:n\in\bZ\}$ has excess $0$ for bounded-variance perturbations. 

In a more recent work \cite{Bufetov}, 
Alexander Bufetov showed that the determinantal sine-process has excess one in $PW$. This work was the origin of our interest in studying the excess of various random point processes.

In the recent work \cite{BSZ}, Bourgade, Sodin, and Zeitouni study this question for the $\operatorname{Sine}_\beta$ process on $\bR$ (Bufetov's case corresponds to $\beta=2$). For that process, the excess is also a piecewise constant function of $\beta$. 
The proofs in \cite{BSZ} are also based on the theory of log-correlated fields. In that case,
the fields are one-dimensional and non-Gaussian (the latter makes the probabilistic part considerably more involved).

\medskip
\noindent\textit{Acknowledgement.} 
We thank Ofer Zeitouni for several patient explanations of the basics of the theory of log-correlated random fields. 
Without these explanations, this work would probably not have been completed.

The visit of Alexander Borichev to Tel Aviv in April 2023 during which this work was initiated was supported by the Israel Science Foundation,
grant 1288/21. The work of Alexander Borichev was partially supported by ANR Project ANR-24-CE40-5470. 
The work of Mikhail Sodin was partially supported by the Israel Science Foundation grants 1288/21 and 2319/25.

\medskip
\noindent\textit{Use of AI tools.} AI tools were used during the preparation of this paper 
to digest some probabilistic tools pertaining to log-correlated fields and to simplify the proof of the lower bounds in Section~\ref{appendix-exp-sum},
to proofread the manuscript (in particular, to identify and help correct some blunders in our original arguments), and to edit the text. Mathematical ideas are due to the authors. 


\medskip
\noindent\textit{Notation.}
\begin{itemize}

\item $m$ is the planar Lebesgue measure.

\item $B$ is the Bargmann--Fock Hilbert space of entire functions with the scalar product
\[
\langle F,G\rangle_B=\int_{\bC} F(z) \bar G(z) e^{-\pi |z|^2}\,{\rm d}m(z).
\]
\item We denote by $Z(F)$ the zero set of the entire function $F$.

\item $\lambda$ is always a point from the standard lattice $\bZ^2$; $\prod_\lambda'$ 
denotes the product $\prod_{\lambda\in\bZ^2\setminus\{0\}}$, and $\sum_\lambda'$ denotes the sum $\sum_{\lambda\in\bZ^2\setminus\{0\}}$.

\item The variables $\xi_\lambda$, $\lambda\in\bZ^2$, are independent, identically distributed complex Gaussians with  variance $b^2$; that is, $\re \xi_\la$ and $\im \xi_\la$ are independent real Gaussians with variance $b^2/2$. 

\item $\Lambda(b)=\{\lambda+\xi_\lambda:\lambda\in\bZ^2\}$ is the perturbed lattice.

\item
Throughout the paper, $c$ and $C$ denote various positive constants that may depend on  $b$, unless explicitly stated otherwise. Dependence on any other parameters will be indicated explicitly. We tacitly assume that $c<1<C$, and that decreasing the value of $c$ or increasing the value of $C$ does not cause any damage. The values of these constants may vary from line to line. 

\item
For $A,B$ positive, we write $A\lesssim B$ if there exists a constant $C$ so that $A\leq CB$. 
We also write $A=O(B)$ in this case. Then $A \gtrsim B$ means that $B \lesssim A$ and 
$A \simeq B$ means that $A \lesssim B$, and $A \gtrsim B$. 

\end{itemize}

\section{Preliminaries} \label{section2}

Here, we collect several elementary facts, which will be used throughout the paper.

\begin{claim}\label{claim0}
Almost surely, the following holds:
\begin{itemize}
\item[\rm (a)]
For all sufficiently large $R \ge R_\omega$ (with random $R_\omega$)
\[
\max_{|\lambda|\le R}|\xi_\lambda|
\lesssim \sqrt{\log R},
\]
with a deterministic implicit constant.
\item[\rm (b)]
\[
|\xi_\lambda|\lesssim \sqrt{\log|\lambda|}
\]
for all sufficiently large $|\lambda|$, again with a deterministic implicit
constant.
\item[\rm (c)]
The series
\[
\sum\nolimits_{\lambda}'\frac{|\xi_\lambda|^2}{|\lambda|^3},
\qquad
\sum\nolimits_{\lambda}'\frac{|\xi_\lambda|^3}{|\lambda|^3}
\]
converge.
\item[\rm (d)]
The series
\[
\sum\nolimits_{\lambda}'\frac{\xi_\lambda}{\lambda^2},
\qquad
\sum\nolimits_{\lambda}'\frac{\xi_\lambda^2}{\lambda^2}
\]
converge.
\end{itemize}
\end{claim}

\noindent The properties (a)--(c) are straightforward, while (d)
follows from the standard convergence criterion for series of
independent centered $L^2$ random variables.

\begin{claim}\label{claim1}
\begin{equation}
|z|^2 \sum\nolimits_{\lambda}'\frac1{|\lambda|^2|z-\lambda|^2} 
= 4\pi\log(1+|z|)+O_{c_0}(1),\qquad \dist(z,\bZ^2)\ge c_0. 
\label{eq:lattice-sum_new}
\end{equation}
\end{claim}

\begin{proof}
We split the sum on the LHS into three regions: $\{\la\colon |\la|<|z|/2\}$, $\{\la\colon |z-\la| < |z|/2\}$, and $\{\la\colon |\la|\ge |z|/2, |z-\la|\ge |z|/2\}$.
The sum over the third region is bounded uniformly in $z$, while the sums over the first and the second regions equal each other, 
up to a bounded summand.  Hence,
\begin{equation}
\text{LHS of~\eqref{eq:lattice-sum_new}}
=2|z|^2\sum\nolimits_{|\lambda|\le|z|/2}'\frac1{|\lambda|^2|z-\lambda|^2} + O_{c_0}(1). 
\label{eq:lattice-sum-half_new}
\end{equation}
For $\dist(z,\bZ^2)\ge c_0$, $1\le|\lambda|\le|z|/2$, the partial derivatives of the function
\[
\lambda\mapsto\frac1{|\lambda|^2|z-\lambda|^2}
\]
are
\[
O\left(\frac1{|z|^2|\lambda|^2}\left(\frac1{|z|}+\frac1{|\lambda|}\right)\right)
=O\left(\frac1{|z|^2}\cdot\frac1{|\lambda|^3}\right).
\]
Hence, the sum on the RHS of~\eqref{eq:lattice-sum-half_new} equals
\begin{align*}
2|z|^2&\iint_{1\le|\lambda|\le|z|/2}\frac{{\rm d}m(\lambda)}{|\lambda|^2|z-\lambda|^2} + O(1) \\
&= 2r^2\int_1^{r/2}\frac{{\rm d}\rho}{\rho}\int_{-\pi}^{\pi}\frac{{\rm d}\theta}{|r-\rho e^{{\rm i}\theta}|^2}+O(1), \qquad r=|z|,\ \rho=|\lambda| \\
&=2r^2\int_1^{r/2}\frac{2\pi}{r^2-\rho^2}\frac{{\rm d}\rho}{\rho} + O(1) \\
&=4\pi\int_1^{r/2}\left(1+O\left(\frac{\rho^2}{r^2}\right)\right)\frac{{\rm d}\rho}{\rho} + O(1) \\
&=4\pi\log(1+r) + O(1),
\end{align*}
proving the claim.
\end{proof}

\section{The excess of $\Lambda (b)$ is finite} \label{section3}

In this section we prove the following:
\begin{lemma}\label{lem:uniqueness-one-removed}
Almost surely, the set $\Lambda(b)$ with one point removed is a uniqueness set for the Bargmann--Fock space $B$.
\end{lemma}

\begin{lemma}\label{lem:upper-excess}
Almost surely, the set $\Lambda(b)$ with $2+\lfloor2\pi b^2\rfloor$ points 
removed is a zero set of a function in $B$.
\end{lemma}

\begin{corollary}\label{cor:finite-excess}
Almost surely, the Bargmann--Fock excess $E(\Lambda(b))$ is finite. Furthermore,
\[
1\le E(\Lambda(b)) \le 1+\lfloor 2\pi b^2 \rfloor.
\]
\end{corollary}

\subsection{Proof of Lemma~\ref{lem:uniqueness-one-removed}}

Let $F\in B$ be a function that vanishes on the set
\[
\{\lambda+\xi_\lambda\}_{\lambda\in\Lambda},\qquad \Lambda=\bZ^2\setminus\{0\}.
\]
We will show that a.s. $F=0$. Here and elsewhere, we use notation
\[
\sum'\nolimits_R\varphi(\lambda)
=\sum'\nolimits_{|\lambda|\le R}
\varphi(\lambda).
\]

By Jensen's formula combined with Jensen's inequality (concavity of the logarithm), we have
\begin{align*}
\sum'\nolimits_R\log_+\frac{R}{|\lambda+\xi_\lambda|}+\log|F(0)|
&\le\int_{-\pi}^{\pi}\log|F(Re^{{\rm i}\theta})|\frac{{\rm d}\theta}{2\pi} \\
&\le\frac12\log\int_{-\pi}^{\pi}|F(Re^{{\rm i}\theta})|^2\frac{{\rm d}\theta}{2\pi}. 
\end{align*}
To proceed, we need to estimate from below the sum on the LHS. We start with the relation
\begin{equation}
\sum'\nolimits_R\log\frac R{|\lambda|}
=\frac\pi2R^2-\log R+O(1), 
\label{eq:sigma-jensen}
\end{equation}
which follows, for instance, from the Jensen formula applied to the function $\sigma(z)/z$. So, we need to juxtapose $\log (R/|\lambda|)$ with $\log_+ (R/|\lambda+\xi_\lambda|)$ 
for $\lambda\in\Lambda$, $|\lambda|<R$.

For $0<r\le R$ and $s>0$, we have 
\[
\log\frac{R}r - \log_+\frac{R}s \le \log\frac{s}r\,.
\]
Furthermore, if $s=r|1+w|$, $w\in\bC$, then 
\[
\log\frac{s}r = \log |1+w| \le \Re w - \frac12 \Re w^2 + C|w|^3.
\]
Applying this with 
\[
r=|\la|, \quad s=|\la+\xi_\la|, \quad w = \frac{\xi_\la}\la\,,
\]
and summing over $\la$, we get
\[
\sum\nolimits_R' \log\frac{R}{|\la|} - \sum\nolimits'_R \log_+\frac{R}{|\la+\xi_\la|} 
\le \Re \sum\nolimits'_R \frac{\xi_\la}\la 
- \frac12 \Re \sum\nolimits'_R \Bigl( \frac{\xi_\la}\la \Bigr)^2
+ O\Bigl( \sum\nolimits' \Bigl| \frac{\xi_\la}{\la} \Bigr|^3 \Bigr).
\]
Recalling (c) and (d) from Claim~\ref{claim0}, we obtain
\begin{align*}
\sum\nolimits'_R \log\frac{R}{|\la+\xi_\la|} &\ge
\sum\nolimits_R' \log\frac{R}{|\la|} 
- \Re \sum\nolimits'_R \frac{\xi_\la}\la  - C_\omega \\
&\stackrel{\eqref{eq:sigma-jensen}}= 
\frac{\pi}2 R^2 - \log R - \Re \sum\nolimits'_R \frac{\xi_\la}\la - C_\omega.
\end{align*}

Let $\Omega$ be our probability space on which the Gaussian random variables 
$\xi_\lambda=\xi_\lambda(\omega)$, $\omega\in\Omega$, $\lambda\in\Lambda$, live. 
The map $T\colon \Omega\to\Omega$,
\[
\xi_\lambda(T\omega)=-\xi_\lambda(\omega),\qquad \omega\in\Omega,\ \lambda\in\Lambda,
\]
is measure-preserving. Therefore, we also have
\[
\sum\nolimits'_R \log\frac{R}{|\la-\xi_\la|} \ge
\frac{\pi}2 R^2 - \log R + \Re \sum\nolimits'_R \frac{\xi_\la}\la - C_\omega.
\]
Combining these bounds, we see that, almost surely, 
$$
\max\left[\sum\nolimits_R'\log_+\frac R{|\lambda+\xi_\lambda|},\ 
\sum\nolimits_R'\log_+\frac R{|\lambda-\xi_\lambda|}\right]
\ge\frac\pi2R^2-\log R- C_\omega, 
\qquad R\ge 1.
$$

Let $F$ and $G$ be entire functions vanishing on $\{\lambda+\xi_\lambda\}_{\lambda\in\Lambda}$ and $\{\lambda-\xi_\lambda\}_{\lambda\in\Lambda}$, respectively. Then
$$
\max\left[\log\int_{R\bT}|F|^2,\ \log\int_{R\bT}|G|^2\right]\\
\ge\pi R^2-2\log R-C_\omega,\qquad R\ge1,
$$
whence,
\[
\int_{R\bT}|F|^2+\int_{R\bT}|G|^2\ge c_\omega e^{\pi R^2-2\log R},\qquad R\ge1,
\]
and
\[
\int_0^\infty\left[\int_{-\pi}^{\pi}\big(|F(Re^{{\rm i}\theta})|^2+|G(Re^{{\rm i}\theta})|^2\big)\,{\rm d}\theta\right]e^{-\pi R^2}R\,{\rm d}R
\gtrsim\int_1^\infty\frac{{\rm d}R}{R}=\infty.
\]
That is, at least one of the functions $F$ and $G$ does not belong to the Bargmann--Fock space $B$.

Note that the events
\[
\mathcal E=\big\{\{\lambda+\xi_\lambda\}_{\lambda\in\Lambda}\text{ is a uniqueness set for }B\big\}, 
\mathcal E'=\big\{\{\lambda-\xi_\lambda\}_{\lambda\in\Lambda}\text{ is a uniqueness set for }B\big\}
\]
have equal probabilities, and, by what we have shown, $\bP(\mathcal E)\ge\frac12$. 
Since $\mathcal E$ is a tail event, we conclude that $\bP(\mathcal E)=1$, proving the lemma. \qed

\subsection{Meet the random meromorphic function $h$}

Set
\[
h(z) = \prod\nolimits_\lambda'
\frac{z-\lambda-\xi_\lambda}{z-\lambda}\,\frac{\lambda-\xi_\lambda}{\lambda}.
\]

\begin{lemma}\label{lemma:h1}
Almost surely, the random infinite product $h$ converges locally uniformly in $\bC\setminus(\bZ^2\setminus\{0\})$. 
Moreover, for any sufficiently small $c_0>0$,
\begin{equation}\label{eq:variance_h}
\bE [|h(z)|^2] \simeq_{c_0} (1 + |z|)^{4\pi b^2},
\qquad \dist(z, \bZ^2\setminus \{0\}) \ge c_0.
\end{equation}
\end{lemma}

\noindent{\em Proof of Lemma~\ref{lemma:h1}}:
First, we prove the local uniform convergence of the product defining $h$.
Let $K\subset\mathbb C\setminus\bigl(\mathbb Z^2\setminus\{0\}\bigr)$
be a compact set. For $z\in K$ and $|\lambda|$ sufficiently large, the Taylor expansion
of the logarithm gives
\begin{multline*}
\log\left[
\left(1-\frac{\xi_\lambda}{z-\lambda}\right)
\left(1-\frac{\xi_\lambda}{\lambda}\right)
\right]
\\=
-\xi_\lambda
\left(\frac1{z-\lambda}+\frac1\lambda\right)
-\frac{\xi_\lambda^2}{2}
\left(\frac1{(z-\lambda)^2}+\frac1{\lambda^2}\right)
+
O_K\left(\frac{|\xi_\lambda|^3}{|\lambda|^3}\right).
\end{multline*}
By (c) in Claim~\ref{claim0}, the remainder is absolutely summable almost surely. 
Furthermore, uniformly for
$z\in K$,
\[
\frac1{z-\lambda}+\frac1\lambda
=
-\frac{z}{\lambda^2}+O_K(|\lambda|^{-3}),
\]
and
\[
\frac1{(z-\lambda)^2}+\frac1{\lambda^2}
=
\frac{2}{\lambda^2}+O_K(|\lambda|^{-3}).
\]
Thus, by (b)--(d) from Claim~\ref{claim0}, the corresponding series converge uniformly on $K$ almost
surely. This proves the local uniform convergence of the product.

\medskip
To prove~\eqref{eq:variance_h}, we denote by $\zeta\sim N_\bC(0,1)$ a standard complex Gaussian random variable and note that
\begin{multline*}
\bE\biggl[\Bigl|\frac{z-\lambda-\xi_\lambda}{z-\lambda}\cdot\frac{\lambda-\xi_\lambda}{\lambda}\Bigr|^2\biggr]\\
=\bE\biggl[\Bigl(1-\frac{b\zeta}{z-\lambda}-\frac{b\bar\zeta}{\bar z-\bar\lambda}+\frac{b^2|\zeta|^2}{|z-\lambda|^2}\Bigr)
\Bigl(1-\frac{b\zeta}{\lambda}-\frac{b\bar\zeta}{\bar\lambda}+\frac{b^2|\zeta|^2}{|\lambda|^2}\Bigr)\biggr].
\end{multline*}
Since $\bE[\zeta]=\bE[\bar\zeta]=\bE[\zeta^2]=\bE[\bar\zeta^2]=\bE[\zeta|\zeta|^2]=\bE[\bar\zeta|\zeta|^2]=0$ and $\bE[|\zeta|^4]=2$, the RHS equals
\[
1+\frac{b^2}{|z-\lambda|^2}+\frac{b^2}{|\lambda|^2}+\frac{b^2}{\lambda(\bar z-\bar\lambda)}+\frac{b^2}{\bar\lambda(z-\lambda)}+\frac{2b^4}{|\lambda|^2|z-\lambda|^2}
=1+\frac{|z|^2b^2+2b^4}{|\lambda|^2|z-\lambda|^2}.
\]
Hence,
\begin{align*}
&\prod\nolimits'_{\lambda}\bE\biggl[\Bigl|\frac{z-\lambda-\xi_\lambda}{z-\lambda}\cdot\frac{\lambda-\xi_\lambda}{\lambda}\Bigr|^2\biggr]\\
&=\prod\nolimits'_{\lambda}\Bigl(1+\frac{|z|^2b^2+2b^4}{|\lambda|^2|z-\lambda|^2}\Bigr)\\
&=\exp\biggl[\sum\nolimits'_{\lambda}\log\Bigl(1+\frac{|z|^2b^2+2b^4}{|\lambda|^2|z-\lambda|^2}\Bigr)\biggr]\\
&=\exp\biggl[\sum\nolimits'_{\lambda}\Bigl(\frac{b^2|z|^2}{|\lambda|^2|z-\lambda|^2}+O\Bigl(\frac1{|\lambda|^2|z-\lambda|^2}+\frac{|z|^4}{|\lambda|^4|z-\lambda|^4}\Bigr)\Bigr)\biggr]\\
&=\exp\Bigl[b^2|z|^2\sum\nolimits'_{\lambda}\frac1{|\lambda|^2|z-\lambda|^2}+O(1)\Bigr]\\
&\stackrel{\eqref{eq:lattice-sum_new}}{=}\exp\left[4\pi b^2\log(1+|z|)+O(1)\right],\qquad \dist(z,\bZ^2\setminus\{0\})\ge c_0,
\end{align*}
completing the proof. \qed

\subsection{Proof of Lemma~\ref{lem:upper-excess}}

Set
\[
F(z)=\frac{z-\xi_0}{z}h(z)\sigma(z).
\]
We will show that, for $\alpha > 4\pi b^2+2$, 
$$
\int_{\bC}|F(z)|^2e^{-\pi|z|^2-\alpha\log(1+|z|)}\,{\rm d}m(z)<\infty \qquad {\rm a.s.},
$$
which immediately yields that if $P$ is a polynomial of degree bigger than $2\pi b^2+1$ 
that divides the function $F$, then $F/P\in B$, which will give us Lemma~\ref{lem:upper-excess}.

By the integral maximum principle\footnote{Indeed, let $D_\lambda=\{z:|z-\lambda|<\frac34\}$ and $A_\lambda=\{z:\frac1{10}<|z-\lambda|<\frac34\}$. Then $\bC=\bigcup_{\lambda\in\bZ^2}D_\lambda$. Set $F_\lambda(z)=F(z+\lambda)$. Then
\begin{multline*}
\int_{\bC}|F(z)|^2e^{-\pi|z|^2-\alpha\log(1+|z|)}\,{\rm d}m(z)
\le\sum_{\lambda\in\bZ^2}\int_{D_\lambda}|F(z)|^2e^{-\pi|z|^2-\alpha\log(1+|z|)}\,{\rm d}m(z)\\ 
\lesssim\sum_{\lambda\in\bZ^2}\frac{e^{-\pi|\lambda|^2}}{(1+|\lambda|)^\alpha}\int_{\frac34D}\big|F_\lambda(z)e^{-\pi\bar\lambda z}\big|^2\,{\rm d}m(z).
\end{multline*}
Note that, for any analytic function $\varphi$ in the disk $D$ and any $\rho<1$, we have
\[
\int_D|\varphi|^2\,{\rm d}m\lesssim_\rho\int_{D\setminus\rho D}|\varphi|^2\,{\rm d}m.
\]
Thus, the sum on the RHS is
\begin{multline*}
\lesssim\sum_{\lambda\in\bZ^2}\frac{e^{-\pi|\lambda|^2}}{(1+|\lambda|)^\alpha}\int_{\frac34D\setminus\frac1{10}D}|F_\lambda(z)e^{-\pi\bar\lambda z}|^2\,{\rm d}m(z)
\\ \lesssim\sum_{\lambda\in\bZ^2} \int_{A_\lambda}|F(z)|^2e^{-\pi|z|^2-\alpha\log(1+|z|)}\,{\rm d}m(z)
\lesssim\int_{\bC^*}|F(z)|^2e^{-\pi|z|^2-\alpha\log(1+|z|)}\,{\rm d}m(z).
\end{multline*}
}, we have
\[
\int_{\bC}|F(z)|^2e^{-\pi|z|^2-\alpha\log(1+|z|)}\,{\rm d}m(z)
\lesssim\int_{\bC^*}|F(z)|^2e^{-\pi|z|^2-\alpha\log(1+|z|)}\,{\rm d}m(z),
\]
where $\bC^*=\{z\in\bC:\dist(z,\bZ^2)\ge1/10\}$. Furthermore,
\begin{align*}
\int_{\bC^*}|F(z)|^2e^{-\pi|z|^2-\alpha\log(1+|z|)}\,{\rm d}m(z)
&\lesssim \int_{\bC^*}|h(z)|^2|\sigma(z)|^2e^{-\pi|z|^2-\alpha\log(1+|z|)}\,{\rm d}m(z)\\
&\simeq\int_{\bC^*}|h(z)|^2e^{-\alpha\log(1+|z|)}\,{\rm d}m(z).
\end{align*}
Taking the expectation and using~\eqref{eq:variance_h}, we complete the proof. \qed

\section{Sampling functions from $B$} \label{section4}

The following lemma provides a simple criterion for an entire function $F$ to lie in the Bargmann--Fock space $B$. This lemma is essentially a very special case of results proven by Lyubarskii \cite{Lyub} and Seip and Wallsten \cite{SW}. For the reader's convenience, we provide its proof. 

Set $\Gamma=(\bZ^2 + \tfrac12)\cup(\bZ^2 + \tfrac12 {\rm i})$.

\begin{lemma}\label{lem:sampling} 
\begin{itemize}
\item[\rm (a)] Suppose $F\in B$. Then
\begin{equation}
\sum_{\gamma\in\Gamma}|F(\gamma)|^2e^{-\pi|\gamma|^2}<\infty. \label{eq:sampling-series}
\end{equation}
\item[\rm (b)] Let an entire function $F$ satisfy
\[
|F(z)|\le O(|z|^A)e^{\frac\pi2|z|^2},\qquad z\to\infty,
\]
with some $A<\infty$. Suppose that the series~\eqref{eq:sampling-series} converges. Then $F\in B$.
\end{itemize}
\end{lemma}

\subsection{Proof of (a)}
Let $\gamma\in\Gamma$. Set $ F_\gamma(z)=F(z+\gamma)e^{-\pi z\bar\gamma} $.
Then
\[
|F(\gamma)|^2=|F_\gamma(0)|^2
\le\frac1{\pi\rho^2}\int_{\rho\bD}|F_\gamma(\zeta)|^2\,{\rm d}m(\zeta)
=\frac1{\pi\rho^2}\int_{\gamma+\rho\bD}|F(z)|^2e^{-2\pi\Re(z\bar\gamma) + 2\pi|\gamma|^2}\,{\rm d}m(z),
\]
whence
\begin{align*}
\sum_{\gamma\in\Gamma}|F(\gamma)|^2e^{-\pi|\gamma|^2}
&\le\frac1{\pi\rho^2}\sum_{\gamma\in\Gamma}\int_{\gamma+\rho\bD}|F(z)|^2e^{-2\pi\Re(z\bar\gamma)+\pi|\gamma|^2}\,{\rm d}m(z)\\
&=\frac1{\pi\rho^2}\sum_{\gamma\in\Gamma}\int_{\gamma+\rho\bD}|F(z)|^2e^{-\pi|z|^2+\pi|z-\gamma|^2}\,{\rm d}m(z)\\
&\le\frac{e^{\pi\rho^2}}{\pi\rho^2}\|F\|_B^2\qquad\text{for }\rho\le\frac1{2}.
\end{align*}

\subsection{Proof of (b)}
We again use the estimate
$$
\log|\sigma(z)| = \frac\pi2|z|^2 + \log \dist(z,\bZ^2) + O(1). 
$$
Given $w\in\bC$, we set
$ w^*=\lfloor\Re w\rfloor+{\rm i}\lfloor\im w\rfloor \in\bZ^2$, with $|w-w^*|\le\sqrt2$. Consider the entire function
\[
G_w(z)=\sigma\Bigl(z-\frac12\Bigr)\sigma\Bigl(z-w^*-\frac{{\rm i}}2\Bigr)e^{\frac\pi2((1-{\rm i})z+{\rm i}w^*)},
\]
and note that $Z(G_w)=\Gamma$. Since
\begin{align*}
\frac\pi2\Bigl|z-\frac12\Bigr|^2+\frac\pi2\Bigl|z-w^*-\frac{{\rm i}}2\Bigr|^2
&=\frac\pi2\Bigl(|z|^2+|z-w^*|^2-\Re((1-{\rm i})z+{\rm i}w^*)\Bigr)+\frac\pi4,
\end{align*}
we have
\begin{equation}
\log|G_w(z)|=\frac\pi2|z|^2 + \frac\pi2|z-w^*|^2 + \log\dist(z,\Gamma)+O(1). 
\label{eq:Gw-growth}
\end{equation}
In particular,
\begin{equation}
\log|G_w(w)|=\frac\pi2|w|^2+O(1),\qquad \dist(w,\Gamma)\ge\frac1{10}. \label{eq:Gw-at-w}
\end{equation}
For $\gamma\in\Gamma$,
\[
\log|G_w'(\gamma)|=\log\Bigl|\frac{G_w(z)}{z-\gamma}\Bigr|\Bigm|_{z=\gamma}.
\]
The function $z\mapsto G_w(z)/(z-\gamma)$ is analytic in the disk $D(\gamma,1/10)$ and does not va\-nish therein. Hence, 
applying the mean-value property to the harmonic function \newline\noindent $\log|G_w(z)/(z-\gamma)|$ in that disk $D(\gamma,1/10)$ and using estimate~\eqref{eq:Gw-growth}, we get
\begin{equation}
\log|G_w'(\gamma)|=\frac\pi2|\gamma|^2 + \frac\pi2|\gamma-w^*|^2+O(1),\qquad \dist(w,\Gamma)\ge\frac1{10}. \label{eq:Gw-derivative}
\end{equation}
Choose a sequence $R_j\to\infty$ so that $\dist(R_j,\Gamma)\ge c/R_j^2$ (it is possible since, for large $R$, the number of points 
of $\Gamma$ in the annulus $\{R\le|z|\le R+1\}$ is $O(R)$). 
By Cauchy's theorem we have
\[
\frac{F}{G_w}(z)-\sum_{\substack{\gamma\in\Gamma\\|\gamma|<R_j}}\frac{F(\gamma)}{G_w'(\gamma)}\frac1{z-\gamma}
=\frac1{2\pi {\rm i}}\int_{R_j\bT}\frac{F(\zeta)}{G_w(\zeta)}\frac{{\rm d}\zeta}{\zeta-z}.
\]
Letting $j\to\infty$ and using~\eqref{eq:Gw-growth}, we see that the integral on the RHS is
\[
O(R_j^3)R_j^Ae^{-\frac\pi2R_j^2 + O_w(R_j)} = o(1).
\]
Thus,
\[
F(z)=G_w(z)\sum_{\gamma\in\Gamma}\frac{F(\gamma)}{G_w'(\gamma)(z-\gamma)},
\]
and finally,
\[
F(w)=G_w(w)\sum_{\gamma\in\Gamma}\frac{F(\gamma)}{G_w'(\gamma)(w-\gamma)}.
\]

Put $ \bC^*=\{z\in\bC:\dist(z,\Gamma)\ge1/10\} $.
Let
\[
\alpha(\gamma)=|F(\gamma)|e^{-\frac\pi2|\gamma|^2}.
\]
Then $\alpha\in\ell^2(\Gamma)$, and
\begin{align*}
\int_{\bC^*}|F(w)|^2e^{-\pi|w|^2}\,{\rm d}m(w)
&\lesssim\int_{\bC^*}\Bigl|\sum_{\gamma\in\Gamma}\frac{F(\gamma)}{G_w'(\gamma)(w-\gamma)}\Bigr|^2|G_w(w)|^2e^{-\pi|w|^2}\,{\rm d}m(w)\\
&\stackrel{\eqref{eq:Gw-at-w}}{\lesssim}\int_{\bC^*}\Bigl(\sum_{\gamma\in\Gamma}\frac{\alpha(\gamma)}{|G_w'(\gamma)|e^{-\frac\pi2|\gamma|^2}|w-\gamma|}\Bigr)^2\,{\rm d}m(w).
\end{align*}
By \eqref{eq:Gw-derivative}, 
\[
|G_w'(\gamma)| e^{-\frac\pi2 |\gamma|^2} = e^{\frac\pi2 |\gamma-w^*|^2 + O(1)} \gtrsim 
e^{c|\gamma-w|^2}
\]
with any fixed $c<\tfrac\pi2$. Hence, the integral on the RHS is
\begin{align*}
&\lesssim\int_{\bC^*}\Bigl(\sum_{\gamma\in\Gamma}\alpha(\gamma)e^{-c|\gamma-w|^2}\Bigr)^2\,{\rm d}m(w)\\
&=\sum_{\gamma_1,\gamma_2\in\Gamma}\alpha(\gamma_1)\alpha(\gamma_2)
\int_{\bC^*}e^{-c(|\gamma_1-w|^2+|\gamma_2-w|^2)}\,{\rm d}m(w).
\end{align*}
Since
\[
|\gamma_1-w|^2+|\gamma_2-w|^2\ge\frac12|\gamma_1-\gamma_2|^2,
\]
we bound the RHS by
\begin{align*}
&\lesssim\sum_{\gamma_1,\gamma_2\in\Gamma}\alpha(\gamma_1)\alpha(\gamma_2)e^{-\frac{c}4|\gamma_1-\gamma_2|^2}
\int_{\bC^*}e^{-\frac{c}2(|\gamma_1-w|^2+|\gamma_2-w|^2)}\,{\rm d}m(w)\\
&\lesssim\sum_{\gamma_1,\gamma_2\in\Gamma}\alpha(\gamma_1)\alpha(\gamma_2)e^{-\frac{c}4|\gamma_1-\gamma_2|^2}\\
&\le\frac12\sum_{\gamma_1,\gamma_2\in\Gamma}(\alpha(\gamma_1)^2+\alpha(\gamma_2)^2)e^{-\frac{c}4|\gamma_1-\gamma_2|^2}\\
&\le\sum_{\gamma_1\in\Gamma}\alpha(\gamma_1)^2\sum_{\gamma_2\in\Gamma}e^{-\frac{c}4|\gamma_1-\gamma_2|^2} \\
&\lesssim\sum_{\gamma\in\Gamma}\alpha(\gamma)^2<\infty.
\end{align*}
Applying the integral maximum principle (see Section~3.2) we conclude that $F\in B$. \qed

\section{Approximating $\log|h|$ by a truncated field} \label{section5}

To proceed we need accurate information about the behaviour of
the function $\log |h|$. It appears that this function can be relatively 
well approximated by a truncated random Gaussian field $\Ifar$.
We define the cut-off $\rho(z)=\log^2|z|$, 
and set
\[
\Ifar (z) =
\Re  \mathop{\sum\nolimits'}_{|\lambda-z|>\rho(z)}
\xi_\lambda\Bigl(\frac1{z-\lambda}+\frac1\lambda\Bigr),
\]
and
\[
\Vnear (z)
= \mathop{\sum\nolimits}_{|\lambda-z|\le \rho(z)}
\log\Bigl|1-\frac{\xi_\lambda}{z-\lambda}\Bigr|.
\]
\begin{lemma}\label{lemma:representation} 
Almost surely, we have 
\[
\log |h(z)| = - \Ifar (z) + \Vnear (z) + O_{c_0}(1),
\]
uniformly in $z\to\infty$, $\dist(z, \bZ^2)\ge c_0$.
\end{lemma}
\noindent A pleasant feature of this decomposition is that $\Ifar (z)$ and
$\Vnear (z)$ are independent for each fixed $z$. 

\medskip
The following lemma will allow us to discard the potential $\Vnear$.
Set 
$\mathcal A_N^* = \{ z\colon \ e^N\le |z|\le e^{N+1},\dist(z,\mathbb Z^2)\ge c_0\} $.
\begin{lemma}\label{lemma:UB-LB}\mbox{}

\noindent {\rm (i)} Almost surely,
\[
\sup_{\mathcal A_N^*} \Vnear \le o(N).
\]

\noindent{\rm (ii)}
Given $M>0$, there exists  $K = K(M)$
such that
\[
\sup_{z\in\mathcal A_N^*}
\bP\bigl( \Vnear (z) < - K\log N
\bigr) 
\le C_MN^{-M}.
\]
\end{lemma}

\subsection{Proof of Lemma~\ref{lemma:representation}}
The proof needs uniform estimates of the truncated quadratic random field
\[
\Jfar (z) = \mathop{\sum\nolimits'}_{|\la-z|>\rho(z)}
\Bigl( \frac{\xi_\la}{z-\la} \Bigr)^2.
\]

\begin{lemma}\label{lemma:wp} Almost surely, we have $\Jfar (z) = O_{c_0}(1)$,
uniformly in $z\to\infty$, $\dist(z, \bZ^2)\ge c_0$.
\end{lemma}

\subsubsection{Proof of Lemma~\ref{lemma:wp}}
We split the series into three parts (i) $|\lambda|\le |z|/2$, (ii) $|z|/2< |\lambda|\le 2|z|$, and (iii) $|\lambda|>2|z|$. 

\smallskip\noindent {(i)} $|\lambda|\le |z|/2$.
Consider the series
\[
S(R) = \mathop{\sum\nolimits'}_{|\lambda|\le R}|\xi_\lambda|^2.
\]
Note that $ \bE [S(R)]=O(R^2) $ and, by independence of $\{\xi_\lambda\}$,
$ \operatorname{Var}[S(R)]=O(R^2) $. This yields that, almost surely,
\begin{equation}\label{eq:10'}
S(R)=O(R^2).
\end{equation}
Indeed,
\begin{align*}
\bP\bigl(S(2^n)>2\bE[S(2^n)]\bigr)
&\le \bP\bigl(|S(2^n) - \bE[S(2^n)]| > \bE[S(2^n)]\bigr) \\
&\le \frac{\operatorname{Var}[S(2^n)]}{(\bE[S(2^n)])^2} =
O(4^{-n}).
\end{align*}
Hence, by Borel--Cantelli, almost surely, for sufficiently large $n$,
\[
S(2^n)\le 2\mathbb E[S(2^n)] =
O (4^n).
\]
Since the sum $S(R)$ is monotonic in $R$, \eqref{eq:10'} holds, and therefore, a.s., uniformly in $z$ with $|z|\ge1$, we have 
\begin{equation}\label{eq:20'}
|z|^{-2} \mathop{\sum\nolimits'}_{|\lambda|\le |z|/2}|\xi_\lambda|^2 = O(1).
\end{equation}

Next,
$$
\mathop{\sum\nolimits'}_{|\lambda|\le |z|/2}
\Bigl( \frac{\xi_\la}{z-\la} \Bigr)^2=z^{-2} \mathop{\sum\nolimits'}_{|\lambda|\le |z|/2}\xi_\lambda^2+ O\Bigl(z^{-3}\mathop{\sum\nolimits'}_{|\lambda|\le |z|/2}|\xi_\lambda|^2|\lambda|\Bigr).
$$
Summing by the dyadic annuli $2^{-k-1}|z|< |\lambda|\le 2^{-k}|z|$ and using \eqref{eq:20'}, we obtain that a.s. 
$$
\mathop{\sum\nolimits'}_{|\lambda|\le |z|/2}|\xi_\lambda|^2|\lambda|=O(|z|^3),
$$
which proves the claim of Lemma in case (i). 

\medskip\noindent (ii) $|z|/2< |\lambda|\le2|z|$. 
We set $\mathcal A_N = \{z\colon e^N \le |z|<e^{N+1}\}$, and 
\[
J_N(z)
=
\mathop{\sum\nolimits}_{\substack{|z|/2<|\lambda|\le2|z|\\|\lambda-z|>\rho(z)}}
\frac{\xi_\lambda^2}{(z-\lambda)^2}
=
\sum_\lambda a_\lambda(z)\xi_\lambda^2,
\]
where
\[
a_\lambda(z)
=
\frac{
\mathbf 1_{\{|\lambda-z|>\rho(z),\,|z|/2<|\lambda|\le2|z|\}}
}{(z-\lambda)^2},
\qquad z\in\mathcal A_N.
\]
Then,
\[
\max_\lambda |a_\lambda(z)|
\lesssim
\rho(z)^{-2}
\lesssim
N^{-4},
\]
and
\[
\mathop{\sum\nolimits}_\lambda|a_\lambda(z)|^2
\le
\mathop{\sum\nolimits}_{|\lambda-z|\ge\rho(z)}
\frac1{|z-\lambda|^4}
\lesssim
\rho(z)^{-2}
\lesssim
N^{-4}.
\]
We fix a $1$-net $\mathcal N_N$ in $\mathcal A_N$ with
$ |\mathcal N_N|\simeq e^{2N} $
and assume that $z\in\mathcal N_N$.

Next, we estimate the exponential moment
$ \bE[e^{t\operatorname{Re}J_N(z)}] $.
First, we compute the exponential moment $\bE[e^{t\operatorname{Re}(a\xi^2)}] $.
We have \[ \xi=\displaystyle \frac b{\sqrt2}(\xi_R+i\xi_I) \]
with $\xi_R,\xi_I\sim\mathcal N(0,1)$ independent and, by rotational invariance of $\xi^2$,
$ a\xi^2\stackrel d=|a|\xi^2 $. So, it suffices to take $a>0$. Then
\[
\operatorname{Re}(a\xi^2)
=
\frac{ab^2}{2}(\xi_R^2-\xi_I^2),
\]
and therefore,
\[
\mathbb E[e^{t\operatorname{Re}(a\xi^2)}]
=
\mathbb E[e^{\frac12tab^2\xi_R^2}]
\cdot
\mathbb E[e^{-\frac12tab^2\xi_I^2}].
\]
For a standard real Gaussian $X$,
\[
\mathbb E[e^{sX^2}]
=
\frac1{\sqrt{2\pi}}
\int_{-\infty}^{\infty}e^{sx^2-x^2/2}\,dx
=
\frac1{\sqrt{1-2s}},
\qquad
s<\frac12.
\]
Hence,
\[
\mathbb E[e^{t\operatorname{Re}(a\xi^2)}]
=
\frac1{\sqrt{1-t|a|b^2}\sqrt{1+t|a|b^2}}
=
\frac1{\sqrt{1-t^2|a|^2b^4}},
\]
provided that $ |t||a|b^2<1 $.
By the independence of $\xi_\lambda$'s,
\[
\mathbb E[e^{t\operatorname{Re}J_N(z)}]
=
\mathop{\prod\nolimits}_\lambda
(1-b^4t^2|a_\lambda|^2)^{-1/2}.
\]
For $ |t|\le cN^{2A} $ with sufficiently small $c$, we have 
$ b^4t^2|a_\lambda|^2\le\tfrac12 $,
and
\[
\log\mathbb E[e^{t\operatorname{Re}J_N(z)}]
\lesssim
t^2\mathop{\sum\nolimits}_\lambda|a_\lambda|^2
\lesssim
t^2N^{-2A}.
\]
Then the Chebyshev inequality gives us
\[
\mathbb P\bigl(\operatorname{Re}J_N(z)>1\bigr)
\le
e^{-t+Ct^2N^{-2A}}.
\]
Optimizing in $t$, we choose
$ t=\delta N^4$
with sufficiently small $\delta>0$, and get
\[
\mathbb P\bigl(\operatorname{Re}J_N(z)>1\bigr) 
\le
e^{-cN^4}.
\]
The same applies to $-\operatorname{Re}J_N(z)$ and to $\pm\operatorname{Im}J_N(z)$. Thus,
\[
\mathbb P\bigl(|J_N(z)|>2\bigr) 
\le
Ce^{-cN^4},
\]
uniformly in $z\in\mathcal N_N$. Then, applying the union bound, we get
\[
\mathbb P\bigl( \max_{z\in\mathcal N_N}|J_N(z)|>2 \bigr) 
\le \sum_{z\in\mathcal N_N} \mathbb P\bigl(|J_N(z)|>2\bigr)  \lesssim e^{2N}e^{-cN^4}.
\]
This is summable in $N$. Applying Borel--Cantelli, we see that, almost surely,
\[
\max_{z\in\mathcal N_N}|J_N(z)| = O(1),
\qquad N\to\infty.
\]

It remains to pass to any $z\in\mathcal A_N$.
We need to compare $J_N(z)$ and $J_N(z')$ with $|z-z'|\le1$.
For $\lambda$'s which occur in both sums,
\[
\left|
\frac1{(z-\lambda)^2}
-
\frac1{(z'-\lambda)^2}
\right|
\lesssim
\frac{|z-z'|}{|z-\lambda|^3},
\]
and
\begin{equation}\label{eq:30'}
\mathop{\sum\nolimits}_{\substack{|\lambda-z|>\rho(z)\\ |\lambda-z'|>\rho(z')}}
|\xi_\lambda|^2
\Bigl|
\frac1{(z-\lambda)^2}
-
\frac1{(z'-\lambda)^2}
\Bigr|
\lesssim
N\mathop{\sum\nolimits}_{|\lambda-z|>\rho(z)}
\frac1{|z-\lambda|^3}
\lesssim
\frac N{\rho(z)}
\lesssim
N^{-1}.
\end{equation}
There are also terms $\lambda$ entering or exiting as the cutoffs
$ |z|/2\le|\lambda|\le2|z| $ and $|\lambda-z|>\rho(z) $
change. For the condition $|\lambda-z|>\rho(z)$, a change can occur only when
$ \bigl||z-\lambda|-\rho(z)\bigr|\le C $.
This domain contains
$  O(\rho(z))=O(N^2) $
points. Each corresponding term has absolute value bounded by
\begin{equation}\label{eq:40'}
C\frac{N}{\rho(z)^2}
\lesssim
N^{-3}.
\end{equation}
(here, we again use (a) in Claim~\ref{claim0}, i.e., that
$ \max_{|\lambda|\le e^{N+1}}|\xi_\lambda|^2 \lesssim N $ almost surely).
Thus, the total contribution of these terms is $ O(N^{-1}) $.

For the radial restriction $ |z|/2\le|\lambda|\le2|z| $,
moving $z$ by at most $1$ changes the boundary radius by $O(1)$. Thus, there are
$ O(e^N) $ of such $\lambda$'s. All of them lie either near the circle
$ \{|\lambda|=|z|/2\} $ or near the circle
$ \{|\lambda|=2|z|\} $.
In either case,
$ |\lambda-z|\gtrsim |z| $,
so the total contribution of these terms to $J_N(z)$ is
\begin{equation}\label{eq:50'}
\lesssim
N\cdot e^N\cdot e^{-2N}
\lesssim
Ne^{-N}.
\end{equation}
Combining \eqref{eq:30'}, \eqref{eq:40'}, and \eqref{eq:50'}, we get
\[
|J_N(z)-J_N(z')|
\lesssim
N^{-1}+Ne^{-N}
\lesssim
N^{-1}
=
o(1),\qquad N\to\infty.
\]
This completes the case (ii).

\medskip
\noindent (iii) $|\lambda|>2|z|$. By (d) in Claim~\ref{claim0}, the series $\sum\nolimits' (\xi_\la/\la)^2$ a.s. converges so that the sum 
$\sum\nolimits_{|\lambda|>2|z|} (\xi_\la/\la)^2$ is a.s. bounded. 
Next,
\[
\Bigl|\frac1{(z-\lambda)^2}-\frac1{\lambda^2}\Bigr|=O\Bigl(\frac{|z|}{|\lambda|^3}\Bigr),
\]
so that 
\[
\biggl | \mathop{\sum\nolimits}_{|\lambda|>2|z|} \frac{\xi^2_\la}{(z-\la)^2}-\mathop{\sum\nolimits}_{|\lambda|>2|z|} \frac{\xi^2_\la}{\la^2}\biggr |
\lesssim
|z|
\mathop{\sum\nolimits}_{|\lambda|>2|z|}
\frac{|\xi_\lambda|^2}{|\lambda|^3}.
\]
Summing by dyadic annuli $2^{k}|z|< |\lambda|\le  2^{k+1}|z|$ and using \eqref{eq:20'}, we obtain that a.s. 
$$
\mathop{\sum\nolimits}_{|\lambda|>2|z|}
\frac{|\xi_\lambda|^2}{|\lambda|^3}=O(|z|^{-1}),
$$
which proves the claim of Lemma in case (iii). This completes the proof of Lemma~\ref{lemma:wp}. \qed

\subsubsection{Back to Lemma~\ref{lemma:representation}}
With Lemma~\ref{lemma:wp} at hand, the proof of Lemma~\ref{lemma:representation}
becomes streamlined.

We have
\begin{align*}
\nonumber \log|h(z)| &=
\mathop{\sum\nolimits'}_\lambda \Bigl( \log\left|1-\frac{\xi_\lambda}{z-\lambda}\right|
+ \log\left|1-\frac{\xi_\lambda}{\lambda}\right| \Bigr) \\
\nonumber &= \underbrace{\mathop{\sum\nolimits}_{|\lambda-z|\le\rho(z)} \log\Bigl|1-\frac{\xi_\lambda}{z-\lambda}\Bigr|}_{= \Vnear}
- \underbrace{\operatorname{Re} \mathop{\sum\nolimits'}_{|\lambda-z|>\rho(z)} \xi_\lambda
\Bigl( \frac1{z-\lambda}+\frac1\lambda\Bigr)}_{=\Ifar}
\\
\nonumber \qquad &+\underbrace{\mathop{\sum\nolimits'}_{|\lambda-z|>\rho(z)}
\Bigl( \log\Bigl|1-\frac{\xi_\lambda}{z-\lambda}\Bigr| +
\operatorname{Re}\frac{\xi_\lambda}{z-\lambda}
\Bigr)}_{=I} \\
\nonumber \qquad &+
\underbrace{\mathop{\sum\nolimits'}_\lambda
\Bigl( \log\Bigl| 1-\frac{\xi_\lambda}{\lambda} \Bigr| +
\operatorname{Re}\frac{\xi_\lambda}{\lambda}
\Bigr)}_{=\mathrm{II}}
-
\underbrace{\operatorname{Re}
\mathop{\sum\nolimits}_{|\lambda-z|\le\rho(z)} \frac{\xi_\lambda}{\lambda}
}_{=\mathrm{III}} \\
&=
\Vnear (z) - \Ifar (z) + \mathrm I (z) +\mathrm{II}+\mathrm{III}(z).
\end{align*}
We need to show that, almost surely, the first error term on the RHS remains uniformly bounded as
$\operatorname{dist}\bigl(z, \bZ^2\setminus\{0\}\bigr)\ge c_0$, $z\to\infty$,
the second error term is bounded (it does not depend on $z$), and that the third error 
term is also bounded uniformly in $z$.

\medskip\noindent\underline{Estimate of $\mathrm I$:} 
First, we note that for $\operatorname{dist}\bigl(z, \bZ^2\setminus\{0\}\bigr)\ge c_0$
and $|z|$ sufficiently large, a.s., we have
\[
\Bigl| \frac{\xi_\lambda}{z-\lambda} \Bigr| \le \frac12
\]
(for $|\lambda|\le 2|z|$ we use (a) in Claim~\ref{claim0}, while for $|\lambda|\ge 2|z|$ 
we use (b)). Expanding the logarithm
\[
\log\Bigl| 1-\frac{\xi_\lambda}{z-\lambda} \Bigr|
\]
into the Taylor series, we get
\[
\mathrm I =
-\frac12\operatorname{Re}
\mathop{\sum\nolimits'}_{|\lambda-z|>\rho(z)}
\frac{\xi_\lambda^2}{(z-\lambda)^2}
+
O\Bigl( \mathop{\sum\nolimits'}_{|\lambda-z|>\rho(z)}
\frac{|\xi_\lambda|^3}{|z-\lambda|^3}
\Bigr).
\]
The first term on the RHS was handled in Lemma~\ref{lemma:wp}.  
The $O$-term, almost surely, is bounded uniformly in $\operatorname{dist}\bigl(z,\mathbb Z^2\setminus\{0\}\bigr)\ge c_0$.
Indeed, for $|\lambda|\le |z|/2$ we have $|z-\lambda|\simeq |z|$. So, by (a), in the corresponding part of the sum we have 
\[
\lesssim
\frac{\log^{3/2}|z|}{|z|^3}\cdot |z|^2
= \frac{\log^{3/2}|z|}{|z|}
= o(1).
\]
For $|\lambda|\ge 2|z|$, we have $|z-\lambda|\simeq|\lambda|$, so, by Claim~\ref{claim0}~(c), the corresponding part of the sum is uniformly bounded.
In the case $|\lambda|\simeq|z|$, applying Claim~\ref{claim0}~(a), we get
\begin{multline*}
\mathop{\sum\nolimits}_{\substack{|\lambda-z|>\rho(z)\\|\lambda|\simeq|z|}}
\frac{|\xi_\lambda|^3}{|z-\lambda|^3}
\lesssim \log^{3/2}|z|
\mathop{\sum\nolimits}_{\substack{|\lambda-z|>\rho(z)\\|\lambda|\simeq|z|}}
\frac1{|z-\lambda|^3} \\
\lesssim \frac{\log^{3/2}|z|}{\rho(z)}
= (\log|z|)^{-1/2}
= o(1), \qquad |z|\to\infty.
\end{multline*}

\medskip\noindent
\underline{Estimate of $\mathrm{II}$:}
Since we need to consider only the tail of the series, we can assume that
$ |\xi_\lambda/\lambda|~\le~\tfrac12$,
and as above expand the logarithm into the Taylor series. We get
\[
-\frac12\operatorname{Re}
\mathop{\sum\nolimits}_{|\lambda|\ge M}\frac{\xi_\lambda^2}{\lambda^2}
+
O\Bigl(\mathop{\sum\nolimits}_{|\lambda|\ge M} \frac{|\xi_\lambda|^3}{|\lambda|^3} \Bigr).
\]
By Claim~\ref{claim0}(d), the first series is almost surely finite, while the series in the $O$-term is finite due to statement (c) in Claim~\ref{claim0}.

\medskip\noindent \underline{Estimate of $\mathrm{III}$:}
In this sum $|\lambda|\simeq|z|$, hence, by Claim~\ref{claim0}(a), for $|z|$ large,
$ |\xi_\lambda| \lesssim \sqrt{\log|z|}$,
and therefore,
\[
|\mathrm{III}(z)| \lesssim
\sqrt{\log|z|} \frac{\rho(z)^2}{|z|}
= \frac{\log^{5/2}|z|}{|z|} \to 0,
\]
uniformly in $z$, as $z\to\infty$.

This completes the proof of Lemma~\ref{lemma:representation}. \qed

\subsection{Proof of Lemma~\ref{lemma:UB-LB}}
Recall that $\mathcal A_N^*=\{z\colon e^N \le |z| \le e^{N+1}, \, \dist(z, \bZ^2)\ge c_0\}$,
and that, for $z\in \mathcal A_N^*$, $\rho (z) \sim N^2$. 
The proof of both bounds is based on estimates of the exponential moments of
$V_{\mathrm{near}}$. We start with these estimates.

\begin{claim}\label{claim:beta}
Let $\xi\sim N_{\mathbb C}(0,1)$, and let $a\in\mathbb C$. 
Then, for $-2<t<\infty$,
\[
\log\bE\Bigl[\Bigl| 1-\frac{\xi}{a} \Bigr|^t \Bigr]
\le \frac{O_{t}(1)}{|a|^2}.
\]
\end{claim}

\noindent{\em Proof of Claim~\ref{claim:beta}}:
For bounded $a$ the claim is trivial, while for large $a$ the $1/a$-term vanishes since $ \bE [\xi] = 0 $, 
leaving us with $O(|a|^{-2})$. \qed

\begin{claim}\label{claim:gamma}
For $-2<t<\infty$, $z\in\mathcal A_N^*$,
\[
\bE\Bigl[ e^{t\Vnear (z)} \Bigr] \le N^{O_{t}(1)}.
\]
\end{claim}

\noindent{\em Proof of Claim~\ref{claim:gamma}}:
By independence,
\begin{align*}
\log\bE\Bigl[e^{t\Vnear (z)}\Bigr] &= 
\mathop{\sum\nolimits}_{|\lambda-z|\le \rho(z)} \log\bE\Bigl[\Bigl| 1-\frac{\xi_\lambda}{z-\lambda} \Bigr|^t \Bigr] \\
&\le O_{t}(1) \mathop{\sum\nolimits}_{|\lambda-z|\le\rho(z)} \frac1{|z-\lambda|^2} \qquad {\rm (by\ Claim~\ref{claim:beta})} \\
&\le O_{t}(1)\bigl(\log\rho(z)+O_{c_0}(1)\bigr),
\end{align*}
proving the claim. \qed

\subsubsection{Proof of (ii)} 
The proof immediately follows from Claim~\ref{claim:gamma} applied with $t=-1$. Indeed,
\begin{align*}
\bP\bigl( \Vnear (z) < -K\log N \bigr) &= \bP\bigl( e^{-\Vnear (z)}>N^K \bigr) \\
&\le N^{-K} \bE\bigl[ e^{-\Vnear (z)} \bigr] \qquad {\rm (by\ Chebyshev)} \\
&\le  N^{O(1)-K} \qquad \quad {\rm (by\ Claim~\ref{claim:gamma})} \\
&\le N^{-M},
\end{align*}
provided that $K$ was chosen sufficiently large. \qed

\subsubsection{Proof of (i)}
To proceed with the upper bound in Lemma~\ref{lemma:UB-LB}, we need to slightly modify
Claim~\ref{claim:gamma}. For a fixed finite set $E\subset\mathbb Z^2$, we set
\[
V_E(z) = \sum_{\lambda\in E} \log\Bigl| 1-\frac{\xi_\lambda}{z-\lambda} \Bigr|.
\]
\begin{claim}\label{claim:delta}
For $-2<t<\infty$, $z\in\mathcal A_N^*$, and for any finite set
$E\subset\mathbb Z^2$ which lies within $C\rho(z)$-neighbourhood of  $z$,
\[
\bE \bigl[ e^{tV_E(z)} \bigr] \lesssim  
N^{O_{t,b}(1)}.
\]
\end{claim}

\noindent{\em Proof of {\rm (i)} in Lemma~\ref{lemma:UB-LB}}:
Take a unit square $Q$ with vertices in $\mathbb Z^2$ such that
$ Q\cap\mathcal A_N^*\ne\emptyset$,
and let
\[
\rho (Q) =
\sup\{\rho(w)\colon w\in Q\cap\mathcal A_N^*\}, \quad
E(Q) = \bigl\{\la\in\bZ^2\colon \operatorname{dist}(\lambda,Q)\le \rho (Q) + C \bigr\}.
\]
Note that if $z\in Q$, $\lambda\in\mathbb Z^2$, and $ |\lambda-z|\le\rho(z)$, then $\lambda\in E(Q)$.

Consider the potential $V_{E(Q)}(z)$ and note that, for $t>0$, the function
\[
e^{tV_{E(Q)}(z)}
= \prod_{\lambda\in E(Q)}
\Bigl| \frac{z-\lambda-\xi_\lambda}{z-\lambda} \Bigr|^t
\]
is subharmonic on
$ Q^* = \left\{ z\in Q\colon \operatorname{dist}(z,\mathbb Z^2)\ge c_0 \right\} $.
Given a disk $D$, denote by $\widetilde D$ the concentric disk of half the radius. 
Choose at most $M=M(c_0)$ disks
$D_j$ so that
$ Q^*\subset\displaystyle \bigcup_j \widetilde D_j$ and
$ \operatorname{dist}(D_j,\mathbb Z^2)\ge c_0/10$.
Then, for each $j$,
\[
\exp\bigl(t\sup_{\widetilde D_j}V_{E(Q)}\bigr) 
\lesssim_{c_0} \int_{D_j} \exp (tV_{E(Q)})\,{\rm d}m
\]
(here we used that $e^{t V_{E(Q)}}$ is a non-negative subharmonic function in each $D_j$).
Hence, by Claim~\ref{claim:delta},
\[
\mathbb E \bigl[ \exp\bigl(t\sup_{\widetilde D_j}V_{E(Q)}\bigr) \bigr]
\lesssim_{c_0}
\int_{D_j} \mathbb E \bigl[ \exp (tV_{E(Q)}) \bigr]  \, {\rm d}m 
\lesssim N^{O_{t,b,c_0}(1)}.
\]
Thus,
\[
\mathbb P \bigl( \sup_{\widetilde D_j}V_{E(Q)}\ge \varepsilon N \bigr)
\le N^{O_{t,b,c_0}(1)} e^{-t\varepsilon N},
\]
and therefore,
\[
\mathbb P \bigl( \sup_{Q^*}V_{E(Q)}\ge \varepsilon N \bigr) 
\le M N^{O_{t,b,c_0}(1)} e^{-t\varepsilon N}.
\]

The total number of unit squares $Q$ intersecting the annulus
$\mathcal A_N$ is $\lesssim e^{2N}$. Hence, by the union bound,
\[
\mathbb P \bigl( \sup_{\mathcal A_N^*}V_{E(Q)}\ge\varepsilon N \bigr) 
\le N^{C(t,b,c_0)} e^{(2-t\varepsilon)N}.
\]
Choosing $t$ so large that $t\varepsilon>3$ and applying Borel--Cantelli, we
see that a.s. there exists $N_0$ such that 
\[
\sup_{\mathcal A_N^*}V_{E(Q)}\le\varepsilon N,\qquad N\ge N_0.
\]
Then we take $\varepsilon_m=1/m$, and let
\[
\Omega_m
=
\Bigl\{
\text{eventually in }N,\ 
\sup_{\mathcal A_N^*}V_{E(Q)}\le\frac Nm
\Bigr\}, \quad {\rm and} \quad
\widetilde\Omega =
\bigcap_m\Omega_m.
\]
Clearly,
$\mathbb P(\widetilde\Omega)=1$,
and for each $\omega\in\widetilde\Omega$ and for every $m\ge1$,
\[
\limsup_{N\to\infty} \frac1N \sup_{\mathcal A_N^*}V_{E(Q)}
\le \frac1m.
\]
Therefore,
\[
\limsup_{N\to\infty}
\frac1N \sup_{\mathcal A_N^*}V_{E(Q)} = 0,
\]
i.e., $ \sup_{\mathcal A_N^*}V_{E(Q)} = o(N) $  for $\omega\in\widetilde\Omega$.

It remains to bound the difference between $\Vnear (z)$ and $V_{E(Q)}(z)$
with $z\in Q^*$. We claim that, almost surely,
$$
\sup_{Q\cap \mathcal A_N^*\not=\emptyset}\, \sup_{z\in Q^*} \left|
\Vnear (z) - V_{E(Q)}(z) \right|
= O(\sqrt N),
\qquad N\to\infty.
$$
Indeed, $V_{E(Q)}-V_{\mathrm{near}}$ consists of the contribution from points
$\lambda\in\mathbb Z^2$ with
$ \rho(z)<|\lambda-z|<\rho(z)+3 $.
There are at most $ O(\rho(z))=O(N^2)$ of them. Almost surely, at each of them
$ |\xi_\lambda|\lesssim \sqrt N$ and
\[
\Bigl| \frac{\xi_\lambda}{z-\lambda} \Bigr|
\lesssim \frac{\sqrt N}{N^2}
= N^{-3/2},
\]
and therefore,
\[
\Bigl|
\log\Bigl| 1-\frac{\xi_\lambda}{z-\lambda} \Bigr|
\Bigr|
\lesssim
\frac{|\xi_\lambda|}{|z-\lambda|}
\lesssim
N^{-3/2}.
\]
Thus, the absolute value of the total contribution of these points to
$V_{E(Q)}$ is bounded by \[  O(1)N^2\cdot N^{-3/2} = O(\sqrt N), \]
proving the claim. This completes the proof of (i) in Lemma~\ref{lemma:UB-LB}. \qed

\section{The random exponential sum} \label{section6}

Let $\Gamma$ be one of the shifted lattices $\bZ^2+\frac12$, $\bZ^2+\frac{\rm i}2$.
Given a large $N$, we choose one {\it admissible} disk $\mathscr D=D(a, e^N)$ with $e^N<|a| <e^{N+1}$,
such that $\dist (\mathscr D, 0) \ge e^{N-1}$, and set  
$ \Gamma_N=\Gamma\cap \mathscr D $.
Having at hand Corollary~\ref{cor:finite-excess} and Lemma~\ref{lemma:representation}, 
the next step in our search for the excess of the perturbed lattice $\Lambda(b)$ is to understand the asymptotics of the random exponential sums
\[
S^{\pm}_N(b)=\sum_{\gamma\in\Gamma_N}e^{2 (\pm \Ifar (\gamma) + \Vnear (\gamma))},
\]
which can be viewed as a log-correlated version of the Derrida Random Energy Model. 

Set
\begin{equation}
d(b)=\begin{cases}
1+\pi b^2,&0<b\le1/\sqrt\pi,\\
2\sqrt\pi\,b,&b\ge1/\sqrt\pi.
\end{cases} \label{eq:d-def}
\end{equation}

\medskip
\begin{proposition}\label{prop:exp-sum}
For some $c>0$ and for every $0<\varepsilon<1$,
\begin{equation}
\bP\bigl(\log S^\pm_N(b)>(2d(b)+\varepsilon)N\bigr)\le e^{-c\varepsilon^2N}, \qquad N\ge N_\eps,
\label{eq:prop-upper}
\end{equation}
and
\begin{equation}
\bP\bigl(\log S^\pm _N(b)<(2d(b)-\varepsilon)N\bigr)\to0,\qquad N\to\infty. 
\label{eq:prop-lower}
\end{equation}
Furthermore, for each choice of sign, almost surely, there exists an infinite sequence $(N_j)$ such that
\begin{equation}
S^\pm_N(b)\ge e^{2d(b)N+\sqrt N},\qquad N\in(N_j). \
\label{eq:prop-critical}
\end{equation}
\end{proposition}
\noindent Note that the proof of this proposition is identical for both versions of $S_N(b)$, though for the proof of Theorem~\ref{thm:main} 
we will need the minus-version. We also note that~\eqref{eq:prop-critical} will be used in the proof of Theorem~\ref{thm:main}  only
with $b\ge 1/\sqrt{\pi}$.

\medskip
The random Gaussian field $\Ifar $ has a logarithmically correlated structure, while Lem\-ma~\ref{lemma:UB-LB} hints that the local potential term
$\Vnear$ might not influence the logarithmic asymptotics of $S^\pm_N(b)$. So, it is quite natural to apply a well-developed theory of logarithmically 
correlated random fields, whose heuristics appeal to the branching random walk, see Arguin \cite{Arguin} and Kistler \cite{Kistler} for gentle 
introductions.

The change of the asymptotics at some value $b^*$ is quite typical for the random exponential sums of that kind. For $b>1/\sqrt\pi$, the asymptotics 
of $\log S^\pm_N(b)$ is determined by the maximal term in the sum, while for $b<1/\sqrt\pi$ there are sufficiently many terms in the sum (``thick points'') 
which determine the asymptotics.

In an attempt to make this work reasonably self-contained, we have 
chosen to provide a complete proof of Proposition~\ref{prop:exp-sum}.
All three estimates in this proposition can also be deduced, though 
not directly, from known results on logarithmically correlated 
Gaussian fields. For instance, \eqref{eq:prop-critical} (the most 
intricate part of the proposition) follows from Lemma~2.1 in 
Ding--Roy--Zeitouni~\cite{DRZ}, whose proof, in turn, relies on 
several other results in the literature. Following this route 
would require a reader unfamiliar with the subject to consult 
several additional sources.

\section{Proof of Proposition~\ref{prop:exp-sum}}\label{appendix-exp-sum}

We prove the proposition for $S_N^+(b)$.  The proof for $S_N^-(b)$ is
the same, with all Gaussian variables below replaced by their negatives.
To simplify notation, we write $S_N(b)$ for $S_N^+(b)$.

\subsection{Preliminaries}
For every admissible disk $\mathscr D=D(a,e^N)$ we have, uniformly in
$z\in\mathscr D$,
\begin{equation}\label{eq:app-geometry}
        e^{N-1}\le |z|\le (e+1)e^N,\qquad
        \rho(z) = \log^2 |z| \simeq N^2,\qquad
        \card\Gamma_N=e^{2N+O(1)}.
\end{equation}

We first separate  a Gaussian random variable $\mathcal J_N^0$ independent of $z$ 
from the Gaussian field $\Ifar (z)$. Put $R_N=10e^N$ and
\[
        \mathcal J_N^0
        =
        \Re\mathop{\sum\nolimits'}_{|\lambda|\le R_N}\frac{\xi_\lambda}{\lambda}.
\]
Then
\begin{equation}\label{eq:app-var-J0}
        \Var\mathcal J_N^0
        =
        \pi b^2N+O(1).
\end{equation}

Next, choose an integer $n_N=2\log N+O(1)$ and put $r_N = e^{n_N}$ so that  $\rho (z) \le r_N \le C \rho (z)$ for $z\in\mathscr D$,
and set
\[
\mathcal J_N(z) =
\Re\mathop{\sum\nolimits'}_{r_N<|z-\la|\le e^N}
\frac{\xi_\la}{z-\la}.
\]
Then 
\begin{equation}\label{eq:app-decomp}
        \Ifar(z)
        =
        \mathcal J_N(z) + \mathcal J_N^0+ \mathcal J_{{\rm ext},N}(z),
\end{equation}
where $\mathcal J_N(z)$ is the principal Gaussian field, while $\mathcal J_{{\rm ext},N}(z)$
collects the  negligible terms.

In what follows, we shall repeatedly use the following elementary lattice estimates:
\begin{claim}\label{ClaimA}
For $1\le x<y$,
\begin{equation}\label{eq:app-lattice-annuli}
\mathop{\sum\nolimits}_{x<|z-\lambda|\le y}
 \frac1{|z-\lambda|^2}
 =
 2\pi\log\frac yx+O_{c_0}(x^{-1}),
 \qquad
 \mathop{\sum\nolimits}_{|z-\lambda|>x}
 \frac1{|z-\lambda|^4}
 \lesssim x^{-2}.
\end{equation}
\end{claim}
\begin{proof}
Put  $S_\la = \{w\colon |\Re (w-\lambda)|<1/2,\, |\im (w-\lambda)|<1/2\}$.
To prove this claim we just note that, for $|z-\lambda|\ge 1$,  we get
\[
\Bigl| \frac1{|z-\lambda|^2}-\int_{S_\la} \frac{{\rm d}m(w)}{|z-w|^2}\Bigr|
= O\Bigl(\frac1{|z-\lambda|^3}\Bigr),
\]
and
\[
\frac1{|z-\lambda|^4}\simeq \int_{S_\la }\frac{{\rm d}m(w)}{|z-w|^4}. 
\]
The rest follows by comparing the sums in \eqref{eq:app-lattice-annuli}
with the corresponding integrals over the unit squares $S_\la$ centered at the lattice points
$\la$. Note that replacing the union of the unit squares by the corresponding circular annulus
introduce an error of order $O(x^{-1})$ in the first case, and of order $O(x^{-3})$ in the second case,
coming from strips of bounded width along boundary circles of the annulus.
\end{proof}

Using this claim, we readily estimate the variance of the Gaussian field $\mathcal J_N$:
\begin{equation}\label{eq:app-var-star}
        \Var \mathcal J_N(\gamma)
        =
        \pi b^2N+O(\log N),
        \qquad \gamma\in\Gamma_N,
\end{equation}
uniformly for $\gamma\in\Gamma_N$. Note that
the Gaussian random field $\mathcal J_N$ and the Gaussian random variable  
$\mathcal J_N^0$ have approximately the same variances. 

\medskip
Another application of Claim~\ref{ClaimA}
allows us to discard the term $\mathcal J_{{\rm ext},N}$.
\begin{claim}\label{claim:app-ext}
Uniformly for $\gamma\in\Gamma_N$,
\[
        \Var \mathcal J_{{\rm ext},N}(\gamma)=O(1).
\]
Consequently, for every $\eta>0$,
$$
 \bP\bigl(
 \max_{\gamma\in\Gamma_N}
 |\mathcal J_{{\rm ext},N}(\gamma)|>\eta N
 \bigr) 
 \le e^{-c_\eta N^2}
$$
for all sufficiently large $N$, while, for a sufficiently large
constant $C$,
$$
 \bP\bigl(
 \max_{\gamma\in\Gamma_N}
 |\mathcal J_{{\rm ext},N}(\gamma)|>C\sqrt N
 \bigr)
 =O(e^{-cN}).
$$
\end{claim}

\noindent{\em Proof.}
It is convenient to consider  the complex random variable whose real part is
$\mathcal J_{{\rm ext},N}(z)$.  Since $|z|<4e^N$ on $\mathscr D$ and
$R_N=10e^N$, all lattice points with $|z-\lambda|\le e^N$ satisfy
$|\lambda|\le R_N$.  Thus, this complex random variable equals
$$
 -\mathop{\sum\nolimits}_{|z-\lambda|\le\rho(z)}
      \frac{\xi_\lambda}{\lambda}
 +\mathop{\sum\nolimits}_{\rho(z)<|z-\lambda|\le r_N}
      \frac{\xi_\lambda}{z-\lambda}
 +\mathop{\sum\nolimits'}_{\substack{|z-\lambda|>e^N\\|\lambda|\le R_N}}
      \frac{\xi_\lambda}{z-\lambda}
 +\mathop{\sum\nolimits}_{|\lambda|>R_N}
      \xi_\lambda
      \left(\frac1{z-\lambda}+\frac1\lambda\right).
$$
The four sums use disjoint sets of lattice points.  Their variances are,
respectively,
\[
 O\!\left(\rho(z)^2e^{-2N}\right),\qquad
 O\!\left(\log\frac{r_N}{\rho(z)}\right),\qquad O(1),\qquad O(1).
\]
For the last sum, we use
\[
 \left|\frac1{z-\lambda}+\frac1\lambda\right|
 =
 \frac{|z|}{|\lambda||z-\lambda|}
 \lesssim \frac{e^N}{|\lambda|^2},
 \qquad |\lambda|>R_N.
\]
This proves the variance bound.  The two probability estimates now
follow from the Gaussian tail bound and the union bound, using that 
$\card\Gamma_N=e^{2N+O(1)}$.
\qed

\medskip
We also record two estimates for the local potential $\Vnear$.  By
Claim~\ref{claim:gamma}, for each fixed $t>0$,
\[
        \sup_{\gamma\in\Gamma_N}
        \bE e^{t\Vnear(\gamma)}
        \le N^{C(t)}.
\]
Here and below, \eqref{eq:app-geometry} allows us to use the estimates
from Section~\ref{section5} with $N$ replaced by $N+O(1)$.
Consequently, for every $\eta>0$, choosing $t>4/\eta$ and using the
union bound,
\begin{equation}\label{eq:app-V-upper}
 \bP\Bigl(
 \max_{\gamma\in\Gamma_N}\Vnear(\gamma)>\eta N
 \Bigr)
 \le e^{-N}
\end{equation}
for all sufficiently large $N$ (depending on $\eta$).  On the other
hand, Lemma~\ref{lemma:UB-LB}~(ii) says that for every $M>0$ there is
$K(M)<\infty$ such that
\begin{equation}\label{eq:app-V-lower}
 \sup_{\gamma\in\Gamma_N}
 \bP\bigl(\Vnear(\gamma)<-K(M)\log N\bigr)
 \le C_MN^{-M}.
\end{equation}

\subsection{The upper estimate~\eqref{eq:prop-upper}}
This is by far the easiest part of the proof of Proposition~\ref{prop:exp-sum}.
Set
\[
        T_N=\sum_{\gamma\in\Gamma_N}
        e^{2\mathcal J_N(\gamma)}.
\]
For $0<s\le 1$, we have
\[
\bE [T_N^s] \le 
\sum_{\gamma\in\Gamma_N} \bE \bigl[ e^{2s \mathcal J_N(\gamma)}\bigr]
= \sum_{\gamma\in\Gamma_N} e^{2s^2 \Var \mathcal J_N(\gamma)} \\
\stackrel{\eqref{eq:app-var-star}}= 
\exp \bigl[ (2+2\pi b^2 s^2)N + O(\log N)  \bigr].
\]
Hence, by Chebyshev's inequality, for any $\eta>0$,
\[
\bP\Bigl( \log T_N > \Bigl (\frac2s + 2\pi b^2 s + \eta \Bigr)N \Bigr)
\le e^{- \eta sN + O(\log N)}.
\]
Note that 
$ \displaystyle \min_{s\in (0, 1]} (2/s + 2\pi b^2 s ) = 2d(b) $, so we get
\[
\bP\bigl( \log T_N > (2 d(b) +  \eta) N \bigr)
\le e^{- c(b)\eta N}.
\]

To pass from $T_N$ to $S_N(b)$, we write 
\[
\log S_N(b) \le \log T_N + 2 \mathcal J_N^0 + 2\max_{\Gamma_N} \mathcal J_{\mathrm{ext}, N} + 2\max_{\Gamma_N} \Vnear.
\]
By~\eqref{eq:app-V-upper}, Claim~\ref{claim:app-ext}, and~\eqref{eq:app-var-J0}, we have 
\[
\max_{\Gamma_N} \Vnear \le \eta N, \quad \max_{\Gamma_N} \mathcal J_{\mathrm{ext}, N} \le \eta N, \quad  J_N^0 \le \eta N,
\]
outside an event of probability at most $e^{-N}+e^{-c_\eta N^2} + e^{-c\eta^2 N}$, proving~\eqref{eq:prop-upper}.
\hfill $\Box$

\subsection{The lower bounds: reduction to another estimate}
We are going to prove the following
\begin{proposition}\label{prop:B}
For a sufficiently large constant $C=C(b)>0$, outside an 
event of probability $O(N^{-2})$, we have
\begin{equation}\label{eq:B}
\log \sum_{\gamma\in\Gamma_N} e^{2(\mathcal J_N(\gamma)+\Vnear(\gamma)) }
\ge 2d(b)N - C\sqrt{N}.
\end{equation}
\end{proposition}

First, we show that the lower bounds~\eqref{eq:prop-lower} and~\eqref{eq:prop-critical}
readily follow from~\eqref{eq:B}. Recall that
\[
I_{\mathbb R,\mathrm{far}}(\gamma)
=\mathcal J_N(\gamma)+\mathcal J_N^0 + \mathcal J_{\mathrm{ext},N}(\gamma).
\]
By Claim~\ref{claim:app-ext}, for a sufficiently large constant $C_0$,
\[
\mathbb P\left\{
\max_{\gamma\in\Gamma_N}|J_{\mathrm{ext},N}(\gamma)|
>C_0\sqrt N
\right\}=O(N^{-2}).
\]
Using~\eqref{eq:B} and applying Borel--Cantelli, we obtain that, almost surely,
for all sufficiently large $N$,
\begin{align*}
\log S_N(b)
&\ge  \log\sum_{\gamma\in\Gamma_N}
 \exp\bigl(2(\mathcal J_N(\gamma)+V_{\mathrm{near}}(\gamma))\bigr)
+ 2\mathcal J_N^0 -2 C_0\sqrt N  \\
&\ge 2d(b)N+2\mathcal J_N^0-C_1\sqrt N, \qquad \qquad C_1=C+2C_0.
\end{align*}
The Gaussian random variable $\mathcal J_N^0$, by~\eqref{eq:app-var-J0}, 
has variance of order $N$, and therefore, by the Gaussian tail bound and Borel--Cantelli, 
$\mathcal J_N^0/N \to 0$ almost surely, whence
\[
\liminf_{N\to\infty}\frac{\log S_N(b)}{N}\ge 2d(b)
\qquad\text{almost surely},
\]
which yields~\eqref{eq:prop-lower}.

Furthermore, the centered Gaussian sequence $(\mathcal J_N^0)_{N\ge 1}$
has independent increments 
\[
\mathcal J_{N+1}^0 - \mathcal J_N^0
= \Re\, \sum_{R_N < |\la| \le R_{N+1}} \frac{\xi_\la}\la, 
\qquad R_N = 10 e^N,
\]
and the variance of each increment is $\pi b^2 + o(1)$ as $N\to\infty$.
Hence, by the law of the iterated logarithm, almost surely,
\[
\limsup_{N\to\infty} \frac{\mathcal J_N^0}{\sqrt{2\pi b^2 N \log\log N}} = 1,
\]
and therefore,
$2\mathcal J_N^0\ge (C_1+1)\sqrt N$ for infinitely many $N$.
For these values of $N$, we have
\[
\log S_N(b)\ge 2d(b)N+\sqrt N,
\]
proving (6.4). 

\medskip
Thus, we need to prove~\eqref{eq:B}.
\subsection{Proof of Proposition~\ref{prop:B}}

\subsubsection{Decomposition of the Gaussian field $\mathcal J_N$ by scales}
For $k>n_N$, we  put
\[
 L_k(z)
 =
 \Re\mathop{\sum\nolimits'}_{ 
                     e^{k-1}<|z-\lambda|\le e^k}
        \frac{\xi_\lambda}{z-\lambda}.
\]
Thus,
\begin{equation}\label{eq:app-exact-decomp}
\mathcal J_N(z) = \sum_{n_N < k \le N} L_k(z).
\end{equation}
The decomposition of the Gaussian field $\mathcal J_N(z)$ into annular contributions $L_k$ 
allows us to mimic the tree structure of a branching random walk.

Note that, for each fixed $z$, the random variables $L_k(z)$ are independent Gaussians, and
that by Claim~\ref{ClaimA}, $\Var L_k(\gamma)=\pi b^2 + O(e^{-k})$,  
uniformly for $\gamma\in\Gamma_N$.

\subsubsection{A collection of smaller disks in $\mathscr D$ and truncation of exterior scales}
Put 
\[
N' = N - \lceil 4 \log N \rceil, \quad R = e^{N'}.
\]
Inside the admissible disk $\mathscr D$ we choose a collection $\mathfrak D_N$ of disks $D_j$ of radius $R$, centered 
at points of $\Gamma$, such that the concentric disks $2D_j$ are pairwise disjoint and contained in $\mathscr D$. 
We can do it with \[ \card \mathfrak D_N \simeq e^{2(N-N')} \simeq N^8.\] 

In each of these disks, we consider the truncated Gaussian field
\[
X(z) =\sum_{n_N < k \le N'} \widehat{L}_k(z), 
\]
where
\[
\widehat{L}_k(z) = \frac{L_k(z)}{\sqrt{\Var L_k(z)}}. 
\]
The important observation is that, for $z\in D_j$, the field $X$ depends only on the random variables $\xi_\la$ with $\la\in 2D_j$.
Therefore, the restrictions of $X$ to different disks $D_j$ are independent. 

We will first prove a lower bound in a single disk $D_j$ that holds with probability at least $cN^{-4}$. Having $\simeq N^8$ independent
trials will eventually lead us to~\eqref{eq:B}.

\subsubsection{The barrier set}
It will be convenient to sum the annular contributions $\widehat{L}_k$ starting with the outermost one ($k=N'$) and moving towards the innermost one
($k=n_N+1$). Thus, we set \[ T=N'-n_N=N-6\log N + O(1) \] and introduce the Gaussian random walk
\[
U_s (z) = \sum_{k=N'-s+1}^{N'} \widehat{L}_k(z), \qquad 0 \le s \le T.
\] 
Note that
\[
U_0 (z) = 0, \quad U_T(z) = X(z).
\]

Now, we fix a disk $D_j$ and set
\[
\Gamma' = \Gamma \cap D_j, \quad \card \Gamma' \simeq e^{2N'}.
\]
Given $0<\mu \le 2$, we introduce {\em the barrier event}
\[
H(\gamma) = \{ U_s(\gamma) \le \mu s+1, 0\le s < T, \ \mu T \le U_T(\gamma) \le \mu T +1 \}.
\]
The event  $H(\gamma)$ says that the Gaussian walk $U$ reaches the desired height $\mu T$ without getting
more than one unit ahead of its linear trajectory at any intermediate step. 
Let
\[
Q = \sum_{\gamma\in\Gamma'} \done_{H(\gamma)}.
\]
We need a lower bound for $Q$. For this, we use the second moment method, i.e., will estimate
$\bE [Q]$ from below and $\bE [Q^2]$ from above, and then will use the Paley--Zygmund inequality.

The role of the barrier is to control contributions to the field $X$ from large scales. Given two points $z$ and $w$, 
the annular contributions $\widehat L_k(z)$ and $\widehat L_k(w)$ are strongly correlated when $e^k\gg |z-w|$. 
Without the barrier, an excessively large contribution from these scales could produce a cluster of ``high points'' 
(i.e., points $z$ at which $X(z)\ge\mu T$), making the second moment of their number too large. The barrier suppresses 
such configurations at the expense of only a polynomial loss in the first moment.

\subsubsection{The first moment}
\begin{lemma}\label{LemmaH} We have
\[
\bP(H(\gamma)) \gtrsim T^{-3/2} e^{-\mu^2 T/2},
\]
uniformly for $\gamma\in \Gamma'$.
\end{lemma}
\noindent The immediate corollary is the lower bound for the first moment of $Q$.
Indeed, 
\begin{equation}\label{eq:EQ1}
\bE[Q] = \card(\Gamma') \cdot \bP(H(\gamma)) \gtrsim 
\card(\Gamma') \cdot T^{-3/2} e^{-\mu^2 T/2}
\end{equation}
It is also worth recording here that
\begin{multline*}
\card(\Gamma') \cdot T^{-3/2} e^{-\mu^2 T/2} 
\gtrsim  (N'-n_N)^{-3/2} \exp\bigl[ 2N'-\mu^2(N'-n_N)/2 \bigr] \\
\gtrsim N^{-3/2} \exp\bigl[ 2(N-4\log N + O(1)) - \mu^2 (N-6\log N + O(1))/2  \bigr] \\
\gtrsim \exp\bigl[ (2-\mu^2/2)N - O(\log N) \bigr].
\end{multline*}
Whence, 
\begin{equation}\label{eq:EQ2}
\bE[Q] \gtrsim  e^{(2-\mu^2/2)N - O(\log N)}.
\end{equation}

\noindent{\em Proof of Lemma~\ref{LemmaH}}:
Fix $\gamma\in\Gamma'$ and put
\[
\eta_k=\widehat L_{N'-k+1}(\gamma),\qquad 1\le k\le T.
\]
Then $\eta_1,\ldots,\eta_T$ are independent standard Gaussian random
variables, and $U_s=\sum_{k=1}^s\eta_k$.
Put
\[
E=\{\mu T\le U_T\le\mu T+1\}.
\]
Since $U_T$ is a centered Gaussian random variable of variance $T$,
\[
\mathbb P(E)=\frac{1}{\sqrt{2\pi T}}
\int_{\mu T}^{\mu T+1}e^{-t^2/(2T)}\,dt
\gtrsim T^{-1/2}e^{-\mu^2T/2}.
\]

We first make a purely deterministic observation. Suppose that
$x_1,\ldots,x_T$ are real numbers such that
\[
\mu T\le x_1+\cdots+x_T\le\mu T+1.
\]
Then there exists a cyclic permutation $y_1,\ldots,y_T$ of these
numbers such that
\[
y_1+\cdots+y_s\le\mu s+1,\qquad 1\le s\le T.
\]
Indeed, put
\[
a_k=x_k-\frac1T\sum_{\ell=1}^T x_\ell,
\qquad 1\le k\le T.
\]
Since $\sum_{k=1}^T a_k=0$, cyclically permuting these numbers
starting immediately after a maximal partial sum makes all partial
sums nonpositive. Applying the same cyclic permutation to the
original numbers $x_k$, we obtain
\[
\sum_{k=1}^s y_k
\le\frac{s}{T}\sum_{k=1}^T x_k
\le\mu s+\frac{s}{T}
\le\mu s+1.
\]

Now we return to the random variables $\eta_1,\ldots,\eta_T$.
Denote by $H_m$ the event that their $m$-th cyclic permutation
satisfies the barrier and endpoint conditions defining the event 
$H=H(\gamma)$. By the deterministic observation,
\[
E=\bigcup_{m=0}^{T-1}H_m.
\]
Since the joint distribution of the Gaussian increments $\eta_k$ is invariant
under cyclic permutations, $\mathbb P(H_m)=\mathbb P(H)$ for every $m$.
Hence,
\[
\mathbb P(E)\le\sum_{m=0}^{T-1}\mathbb P(H_m)
=T\, \mathbb P(H).
\]
Combining this with the lower bound for $\mathbb P(E)$, we obtain
\[
\mathbb P(H)\ge\frac1T\, \mathbb P(E)
\gtrsim T^{-3/2}e^{-\mu^2T/2},
\]
completing  the proof. \hfill $\Box$

\subsubsection{The two-point estimate}
Consider two points $z, w \in\Gamma'$ and choose $j=j(|z-w|)$ in $\{0, 1, \ldots , T\}$ to be the largest 
integer for which 
\[
e^{n_N+j} \le \frac12\, |z-w|,
\]
taking $j=0$ if there is no such positive integer.

\begin{lemma}\label{lemma:two-point} We have
\[
\bP(H(z)\cap H(w)) \lesssim e^{-\frac{\mu^2}2 (T+j)}.
\]
\end{lemma}
\begin{proof}
We split the walk at $z$ into two parts
\[
X(z) = U_{T-j}(z) + Y(z),
\]
where $U_{T-j}$ is the contribution from the annuli with larger radii, while 
\[
Y(z) = \sum_{n_N+1\le k \le n_N+j} \widehat{L}_k(z)
\]
is the contribution from the annuli with smaller radii. If $j=0$ we simply set $Y(z)=0$. Note that
$ \Var Y (z) = j $.

First, we claim that 
\begin{equation}\label{eq:two-point1}
H(z) \cap H(w) \subset 
\{ Y(z) + X(w) \ge \mu (T+j)-1 \}.
\end{equation}
Indeed, the barrier together with the end-point condition at $z$ gives $U_{T-j}(z)\le \mu (T-j)+1$, while the end-point conditions at $z$ and $w$
give $X(z) + X(w) \ge 2\mu T$. Hence
\[
Y(z) + X(w) = X(z) + X(w) - U_{T-j}(z) \ge 2\mu T - \mu (T-j) -1 = \mu (T+j) -1,
\]
proving the claim.

To proceed we need to estimate the variance of the Gaussian random variable $Y(z)+X(w)$, which in turn needs the upper 
bound for the covariance of $Y(z)$ and $X(w)$. We claim that uniformly in $z$, $w$, and $j$,
\begin{equation}\label{eq:cov-YX}
|\operatorname{Cov}(Y(z), X(w))| = O(1),
\end{equation}
For $j=0$, this is obvious. Otherwise, setting $d=|z-w|$, we note that all lattice points $\la$ contributing to $Y(z)$ 
satisfy $|\la-z|\le d/2$, and therefore, $|\la-w|\ge d/2$.
Since $\Var L_k(\gamma)=\pi b^2+O(e^{-k})$, the normalizing
factors in the definition of $\widehat L_k$ are bounded above and
away from zero. By the independence of the random variables
$\xi_\la$, only the terms involving the same lattice point can
contribute to the covariance of $Y(z)$ and $X(w)$. Therefore,
\[
\begin{aligned}
|\operatorname{Cov}(Y(z),X(w))|
&\lesssim
\sum_{r_N<|\la-z|\le d/2}
\frac{1}{|z-\la|\,|w-\la|} \\
&\lesssim \frac{1}{d}
\sum_{r_N<|\la-z|\le d/2}\frac{1}{|z-\la|}
= O(1).
\end{aligned}
\]
For the last inequality, we used the fact that the number of lattice
points in each annulus $\ell\le |\la-z|<\ell+1$ is $O(\ell)$,
$\ell\ge1$. This proves~\eqref{eq:cov-YX}.

Since $\Var Y(z)=j$ and $\Var X(w)=T$, we obtain
\[
\Var(Y(z)+X(w))\le \Var Y(z) + \Var X(w) + O(1) \le T+j+O(1)
\]
with the $O(1)$-term independent of $z$, $w$, and $j$.
Applying the Chebyshev inequality to the inclusion
\eqref{eq:two-point1}, and using the formula for the exponential
moment of a centered Gaussian random variable, we get
\begin{align*}
\bP(H(z)\cap H(w)) &\le \bP\{Y(z)+X(w)\ge\mu(T+j)-1\} \\
&\le e^{-\mu^2(T+j)+\mu}\, \bE\big[e^{\mu(Y(z)+X(w))}\big] \\
&= \exp\bigl[ -\mu^2(T+j)+\mu + \frac{\mu^2}2 \Var(Y(z)+X(w)) \bigr] \\
&\lesssim \exp\bigl[ -\frac{\mu^2}{2}(T+j) \bigr] \qquad \qquad ({\rm since\ }0<\mu\le 2),
\end{align*}
completing the proof of Lemma~\ref{lemma:two-point}.
\end{proof}

\subsubsection{The second moment estimate}
\begin{lemma}\label{lemma:second_moment} We have
\begin{equation}\label{eq:PZ-estimate}
\bP\bigl( Q \ge \tfrac12 \bE[Q] \bigr) \gtrsim N^{-4}.
\end{equation}
\end{lemma}
\begin{proof}
Put $q=\card\Gamma'\simeq e^{2N'}$. Expanding the square of $Q$,
we get
\[
\bE[Q^2]=\sum_{z,w\in\Gamma'}\bP(H(z)\cap H(w)).
\]
For each fixed $z\in\Gamma'$, we split the points $w\in\Gamma'$
into groups according to the value of $j=j(|z-w|)$ introduced in
Lemma~\ref{lemma:two-point}. By the choice of $j$, if $j<T$, then
$|z-w|<2e^{n_N+j+1}$. The same bound holds for $j=T$, since
$z$ and $w$ belong to a disk of radius $e^{N'}=e^{n_N+T}$.
Hence, for each $j\in\{0,1,\ldots,T\}$, the number of points $w$
in the corresponding group is $O(e^{2(n_N+j)})$.
Applying Lemma~\ref{lemma:two-point}, we obtain
\begin{align*}
\bE[Q^2]
&\lesssim q\sum_{j=0}^{T}e^{2(n_N+j)}
                         e^{-\frac{\mu^2}{2}(T+j)}\\
&=q e^{2n_N-\frac{\mu^2}{2}T}
       \sum_{j=0}^{T}e^{(2-\frac{\mu^2}{2})j}.
\end{align*}
Combining this with the lower bound~\eqref{eq:EQ1} for the first
moment, we get
\begin{align*}
\frac{\bE[Q^2]}{(\bE[Q])^2}
&\lesssim \frac{T^3}{q}\,
 e^{2n_N+\frac{\mu^2}{2}T}
 \sum_{j=0}^{T}e^{(2-\frac{\mu^2}{2})j}\\
&\lesssim T^3\sum_{j=0}^{T}
 e^{-(2-\frac{\mu^2}{2})(T-j)},
\end{align*}
where in the last step we used that
$q\simeq e^{2N'}=e^{2(n_N+T)}$.
Since $0<\mu\le2$, each term in the last sum is bounded by one,
and therefore
\[
\bE[Q^2]\lesssim T^4(\bE[Q])^2.
\]
By the Paley--Zygmund inequality,
\[
\bP\bigl(Q\ge\tfrac12\bE[Q]\bigr)
\ge\frac14\frac{(\bE[Q])^2}{\bE[Q^2]}
\gtrsim T^{-4}\simeq N^{-4},
\]
completing the proof of Lemma~\ref{lemma:second_moment}.
\end{proof}

\subsubsection{Adding the local potential and passing to the disk $\mathscr D$}
\begin{lemma}\label{lemma:amplification}
Outside an event of probability at most $e^{-cN^4}$, there exists a subset $\mathcal H_N \subset \Gamma_N$ such that 
\begin{equation}\label{eq:amplification1}
\log \card \mathcal H_N \ge \bigl( 2 - \frac{\mu^2}2 \bigr) N - O(\log N), 
\end{equation}
and, for every $\gamma\in\mathcal H_N$,
\begin{equation}\label{eq:amplification2}
X(\gamma)\ge \mu N - O(\log N) \ {\rm and} \  \Vnear(\gamma) \ge - K \log N.
\end{equation}
\end{lemma}
\begin{proof}
Fix a disk $D_j\in\mathfrak D_N$ and recall that
$\Gamma'=\Gamma\cap D_j$. By the choice of $n_N$, we have
$\rho(\gamma)\le r_N=e^{n_N}$ for $\gamma\in\Gamma'$.
The barrier event $H(\gamma)$ depends only on the random variables
$\xi_\lambda$ with $r_N<|\lambda-\gamma|\le R = e^{N'}$, while the local
potential $\Vnear(\gamma)$ depends only on those with
$|\lambda-\gamma|\le\rho(\gamma)$. Thus, for each fixed $\gamma$,
the event $H(\gamma)$ and the random variable $\Vnear(\gamma)$
are independent.

Let $K$ be the constant in~\eqref{eq:app-V-lower} corresponding to the value $M=8$, so that
\[
\sup_{\gamma\in\Gamma_N}
\bP\bigl(\Vnear(\gamma)<-K\log N\bigr)\lesssim N^{-8}.
\]
We introduce the random variable
\[
Q_{\mathrm{bad}}=\card\bigl\{\gamma\in\Gamma'\colon
 H(\gamma)\text{ occurs and }\Vnear(\gamma)<-K\log N\bigr\},
\]
which counts the barrier points at which the local potential is large negative. 
By the aforementioned independence,
\begin{align*}
\bE[Q_{\mathrm{bad}}]
&=\sum_{\gamma\in\Gamma'}\bP(H(\gamma))\,
  \bP\bigl(\Vnear(\gamma)<-K\log N\bigr)\\
&\lesssim N^{-8}\sum_{\gamma\in\Gamma'}\bP(H(\gamma)) =N^{-8}\bE[Q].
\end{align*}
By Chebyshev's inequality,
\[
\bP\bigl(Q_{\mathrm{bad}}>\tfrac14\bE[Q]\bigr)
\le\frac{4\bE[Q_{\mathrm{bad}}]}{\bE[Q]}
\lesssim N^{-8}.
\]
Combining this estimate with Lemma~\ref{lemma:second_moment},
we obtain, for all sufficiently large $N$,
\[
\bP\bigl(Q-Q_{\mathrm{bad}}\ge\tfrac14\bE[Q]\bigr)
\ge\bP\bigl(Q\ge\tfrac12\bE[Q]\bigr)
  -\bP\bigl(Q_{\mathrm{bad}}>\tfrac14\bE[Q]\bigr) \gtrsim N^{-4}.
\]
In other words, putting
\[
\mathcal H(D_j) =\bigl\{\gamma\in\Gamma':
 H(\gamma)\text{ occurs and }\Vnear(\gamma)\ge-K\log N\bigr\},
\]
we have proved that
\begin{equation}\label{eq:good-barrier-points}
\bP\bigl(\card \mathcal H(D_j)\ge\tfrac14\bE[Q]\bigr) \gtrsim N^{-4}.
\end{equation}
This estimate holds uniformly over the disks $D_j\in\mathfrak D_N$.

Observe that the random set $\mathcal H(D_j)$ depends only on the
random variables $\xi_\lambda$ with $\lambda\in 2D_j$. Indeed, this
is true both for the barrier events $H(\gamma)$ and for the local
potentials $\Vnear(\gamma)$, $\gamma\in\Gamma\cap D_j$.
Since the disks $2D_j$ are pairwise disjoint, the events
\[
\bigl\{\card\mathcal H(D_j)\ge\tfrac14\bE[Q]\bigr\},
\qquad D_j\in\mathfrak D_N,
\]
are independent (here $\bE[Q]$ refers to the expectation of the
number of barrier points in the corresponding disk $D_j$).
Recalling that $\card\mathfrak D_N\simeq N^8$ and using
\eqref{eq:good-barrier-points}, we see that the probability that
none of these events occurs is at most
\[
(1-cN^{-4})^{\card\mathfrak D_N}
\le \exp\bigl(-cN^{-4}\card\mathfrak D_N\bigr)
\le e^{-c_1N^4}.
\]
Thus, outside an event of probability at most $e^{-c_1N^4}$,
there exists a disk $D_*\in\mathfrak D_N$ for which the event
in~\eqref{eq:good-barrier-points} occurs.
Put $\mathcal H_N=\mathcal H(D_*)$. Since the lower bound
\eqref{eq:EQ2} holds uniformly over all disks in $\mathfrak D_N$,
we have
\[
\log\card\mathcal H_N
\ge \bigl(2-\frac{\mu^2}{2}\bigr)N-O(\log N),
\]
proving~\eqref{eq:amplification1}.

Furthermore, since the event $H(\gamma)$ occurs for every
$\gamma\in\mathcal H_N$, we have
\[
X(\gamma)=U_T(\gamma)\ge\mu T=\mu N-O(\log N),
\]
where we used that $T=N-6\log N+O(1)$.
Finally, by the definition of $\mathcal H_N$,
\[
\Vnear(\gamma)\ge-K\log N,\qquad \gamma\in\mathcal H_N,
\]
which completes the proof of~\eqref{eq:amplification2} and of the lemma. 
\end{proof}

\subsubsection{Restoring the discarded terms}
To complete the proof of Proposition~\ref{prop:B} we still need to replace the Gaussian field $X$ by the 
Gaussian field $\mathcal J_N$. Write 
\[
\mathcal J_N = \sqrt{\pi}\,b X + A_N + B_N,
\]
where
\[
A_N(z) = \sum_{n_N<k \le N'} (L_k(z) - \sqrt{\pi}b\, \widehat{L}_k(z)),
\]
and 
\[
B_N(z) = \sum_{N'< k \le N} L_k(z).
\]
The estimate of $A_N$ is straightforward:
\begin{claim}\label{claim:A_N}
We have
\[
\bP \bigl( \max_{\Gamma_N} |A_N| > C\sqrt{N}
\bigr) = O(N^{-2}),
\]
provided that the constant $C$ is sufficiently large.
\end{claim}
\begin{proof}
Recalling that $\Var L_k(\gamma) = \pi b^2 + O(e^{-k})$,
and using independence of $L_k(\gamma)$ at a fixed point $\gamma$,
we get
\[
\Var A_N (\gamma) = \sum_{n_N<k\le N'} ( \sqrt{\Var L_k(\gamma)} - \sqrt{\pi} b )^2
\lesssim  \sum_{n_N<k\le N'} e^{-2k} = O(1).
\]
We complete the proof applying the Gaussian tail bound and the union bound over all points $\gamma$ in the disks 
$D_j\in\mathfrak D_N$, whose total number is \(O(e^{2N})\).
\end{proof}

The estimate of the contribution of outer scales is slightly more involved. 
\begin{claim}\label{claim:B_N}
There exists a sufficiently large constant $C$ such that
\[
\max_{D_j\in\mathfrak D_N}\, \max_{\gamma\in \Gamma_N\cap D_j} |B_N(\gamma)| \le C\sqrt{N}
\]
outside an event of probability $O(N^{-2})$.
\end{claim}
\begin{proof}
Let $a_j$ be the center of $D_j$. Since
\[
\Var B_N(a_j)=\sum_{N'<k\le N}\Var L_k(a_j)
=O(N-N')=O(\log N),
\]
and $\card\mathfrak D_N\simeq N^8$, the Gaussian tail bound and
the union bound give
\[
\bP\Bigl(\max_{D_j\in\mathfrak D_N}|B_N(a_j)|>\sqrt N\Bigr)
\lesssim N^8 e^{-cN/\log N}=O(N^{-2}).
\]

Next, we show that, uniformly for $\gamma\in\Gamma_N\cap D_j$,
\[
\Var\bigl(B_N(\gamma)-B_N(a_j)\bigr)=O(1).
\]
Put
\[
E(z)=\{\lambda\in\bZ^2\setminus\{0\}\colon R<|\lambda-z|\le e^N\}.
\]
Then
\[
B_N(z)=\Re\sum_{\lambda\in E(z)}\frac{\xi_\lambda}{z-\lambda}.
\]
By independence of the $\xi_\lambda$,
\begin{align*}
\Var\bigl(B_N(\gamma)-B_N(a_j)\bigr)
=\frac{b^2}{2}\Biggl(
&\sum_{\lambda\in E(\gamma)\cap E(a_j)}
\left|\frac{1}{\gamma-\lambda}-\frac{1}{a_j-\lambda}\right|^2\\
&+\sum_{\lambda\in E(\gamma)\setminus E(a_j)}
\frac{1}{|\gamma-\lambda|^2}
+\sum_{\lambda\in E(a_j)\setminus E(\gamma)}
\frac{1}{|a_j-\lambda|^2}\Biggr).
\end{align*}
Since $|\gamma-a_j|\le R$, for $\lambda\in E(\gamma)\cap E(a_j)$
the distances $|\lambda-\gamma|$ and $|\lambda-a_j|$ are comparable.
Hence the first sum is bounded by
\[
CR^2\sum_{|\lambda-a_j|>R}\frac{1}{|\lambda-a_j|^4}=O(1).
\]

To estimate the second sum, observe that, for
$\lambda\in E(\gamma)\setminus E(a_j)$, either
$|\lambda-a_j|\le R$ or $|\lambda-a_j|>e^N$.
In the first case, $R<|\lambda-\gamma|\le 2R$, and in the
second case, $e^N-R<|\lambda-\gamma|\le e^N$.
Consequently, the second sum is bounded by
\[
\sum_{R<|\lambda-\gamma|\le 2R}\frac{1}{|\lambda-\gamma|^2}
+
\sum_{e^N-R<|\lambda-\gamma|\le e^N}
\frac{1}{|\lambda-\gamma|^2}
=O(1),
\]
where we used $R\le \frac12 e^N$ for sufficiently large $N$
and the elementary lattice point counting estimate.
Interchanging $\gamma$ and $a_j$, we get the same bound for
the third sum. This proves the required variance estimate.

Using again the Gaussian tail bound and the union bound over
at most $O(e^{2N})$ sampling points $\gamma\in D_j$, we get
\[
\bP\Bigl(
\max_{D_j\in\mathfrak D_N}\max_{\gamma\in\Gamma_N\cap D_j}
|B_N(\gamma)-B_N(a_j)|>C_1\sqrt N
\Bigr)
\lesssim e^{2N}e^{-cC_1^2N}=O(N^{-2}),
\]
provided that $C_1$ is sufficiently large.
Combining the two probability estimates, we complete the proof
with $C=C_1+1$.
\end{proof}

\subsubsection{Completing the proof of Proposition~\ref{prop:B}}
Fix $0<\mu\le 2$.
Combining Lemma~\ref{lemma:amplification} with Claims~\ref{claim:A_N}
and~\ref{claim:B_N}, we see that, outside an event of probability
$O(N^{-2})$, there exists a subset $\mathcal H_N\subset\Gamma_N$ such that
\[
\log\card\mathcal H_N\ge
\bigl(2-\frac{\mu^2}{2}\bigr)N-O(\log N),
\]
and, for every $\gamma\in\mathcal H_N$,
\[
\mathcal J_N(\gamma)+\Vnear(\gamma)
=\sqrt\pi\,b X(\gamma)+A_N(\gamma)+B_N(\gamma)+\Vnear(\gamma)
\ge \sqrt\pi\,b\mu N-O(\sqrt N).
\]
Hence, 
\begin{align*}
\log\sum_{\gamma\in\Gamma_N}e^{2(\mathcal J_N(\gamma)+\Vnear(\gamma))}
&\ge \log\sum_{\gamma\in\mathcal H_N}e^{2(\mathcal J_N(\gamma)+\Vnear(\gamma))}\\
&\ge \log\card\mathcal H_N+2\sqrt\pi\,b\mu N-O(\sqrt N)\\
&\ge \bigl(2-\frac{\mu^2}{2}+2\sqrt\pi\,b\mu\bigr)N-O(\sqrt N).
\end{align*}
It remains to observe that
\[
\max_{0<\mu\le 2}\bigl(2-\frac{\mu^2}{2}+2\sqrt\pi\,b\mu\bigr) =2d(b).
\]
This completes the proof of Proposition~\ref{prop:B}. \hfill $\Box$

\section{Proof of Theorem~\ref{thm:main}}

To proceed with the proof of Theorem~\ref{thm:main}, we need a canonical factorization of entire functions in $B$ whose zero set
does not differ too much from $\Lambda (b)$. As above, by $Z(F)$ we denote the zero set of the entire function $F$. By $A \triangle B$ we denote 
the symmetric difference of the sets $A$ and $B$.

\begin{lemma}\label{lemma:factorization}
Suppose that an entire function $F$ with simple zeros belongs to $B$ and that $|Z(F)\triangle\Lambda(b)|<\infty$. Then
\begin{equation}
\label{eq:factorization}
F(z)=\frac{P(z)}{Q(z)}\, \frac{z-\xi_0}{z}\, h(z)\sigma(z),
\end{equation}
where $P$ and $Q$ are polynomials, $Z(P)=Z(F)\setminus\Lambda(b)$, $Z(Q)=\Lambda(b)\setminus Z(F)$. In particular,
\[
|F(z)| e^{-\frac\pi2 |z|^2} \simeq_{c_0} |z|^{-m} e^{-\Ifar (z) + \Vnear (z)}, \qquad \dist(z,\bZ^2)\ge c_0,\, |z|\to\infty, 
\]
with $2\le m=\deg Q-\deg P\le|\Lambda(b)\setminus Z(F)|$.
\end{lemma}

\subsection{Proof of Lemma~\ref{lemma:factorization}}
By the Hadamard factorization theorem
\[
F(z)=\frac{P(z)}{Q(z)}\, \frac{z-\xi_0}{z}\, h(z)\sigma(z)e^{\varphi (z)}, 
\]
where $\varphi$ is a polynomial of degree at most $2$, 
$P$ and $Q$ are polynomials, $P$ vanishes at $Z(F)\setminus\Lambda(b)$ (``redundant zeros'' of $F$), 
while $Q$ vanishes at $\Lambda(b)\setminus Z(F)$, and by Lemma~\ref{lem:uniqueness-one-removed}, 
$\deg P\le\deg Q-2$. We need to show that the polynomial $\varphi $ is constant. 

Put
\[
H(z) = \frac{z-\xi_0}{z}\, h(z)\sigma(z).
\]
Take sufficiently many points $z_1, \, \ldots, \, z_n$ in $\Lambda (b)\setminus Z(Q)$ so that $n+\deg Q > 1+2\pi b^2$, 
and put $T(z) = \prod_{j=1}^n (z-z_j)$. Then, repeating the argument used in the proof of Lemma~\ref{lem:upper-excess}, we see that 
a.s. the entire function $G=H/(QT)\in B$.
Note that $F = P (H/Q) e^\varphi = PTG e^\varphi$. Hence, the entire function $G e^\varphi = F/(PT)$ also lies in $B$ (here we use the division property
of the space $B$: if $F\in B$, and $\alpha\in Z(F)$, then $F(z)/(z-\alpha)$ is also in $B$). Thus, both functions $G$ and $Ge^\varphi$ are 
in $B$.

Suppose now that the polynomial $\varphi$ is non-constant. Then the entire function  $e^\varphi-1$ has infinitely many zeros. 
Take a polynomial $U$ with simple zeros such that $Z(U)\subset Z(e^\varphi-1)$ and $\deg U=\deg Q+\deg T$. Then $H(e^\varphi-1)/U\in B$.
Since $H(e^\varphi-1)/U$ vanishes on $\Lambda (b)$, this contradicts to Lemma~\ref{lem:uniqueness-one-removed} and proves 
the factorization~\eqref{eq:factorization}.

The second part of Lemma~\ref{lemma:factorization} immediately follows from the factorization~\eqref{eq:factorization} and 
the representation of $\log |h|$ provided by Lemma~\ref{lemma:representation}.  \qed

\medskip
Now we proceed with the proof of Theorem~\ref{thm:main}.
Recall that by $\Gamma$ we denote one of the sets $\bZ^2+\frac12$ and $\bZ^2+\frac{\rm i}2$. 
By $d(b)$, $b>0$, we denote the function defined in~\eqref{eq:d-def}.

\subsection{$E(\Lambda(b)) \ge d(b)-1$}\label{subsect:UB_for_E(b)}

First, assume that $F\in B\setminus\{0\}$ and that $d=|\Lambda(b)\setminus Z(F)|<d(b)$.
Then, by Lemma~\ref{lemma:factorization}
\[
|F(\gamma)|^2 e^{-\pi |\gamma|^2} \gtrsim |\gamma|^{-2d} e^{2 (- \Ifar (\gamma) + \Vnear (\gamma))}, \qquad \gamma\in\Gamma,
\]
and
\[
\sum_{\gamma\in\Gamma}|F(\gamma)|^2e^{-\pi|\gamma|^2}
\gtrsim\sum_{\gamma\in\Gamma}|\gamma|^{-2d}e^{2( - \Ifar (\gamma) + \Vnear (\gamma)    )}.
\]
Given large $N$, take an admissible disk $\mathscr D = D(a, e^N)$  
and set  $ \Gamma_N =\Gamma\cap \mathscr D$ as at the beginning of Section~\ref{section6}. Then,
\begin{multline*}
\sum_{\gamma\in\Gamma}|\gamma|^{-2d}e^{2 (-\Ifar (\gamma) + \Vnear (\gamma))}
\gtrsim  \sum_{N\ge1}\sum_{\gamma\in\Gamma_N}|\gamma|^{-2d}e^{2 (-\Ifar (\gamma) + \Vnear (\gamma))} \\
\simeq\sum_{N\ge1}e^{-2dN}\sum_{\gamma\in\Gamma_N}e^{2 (-\Ifar (\gamma) + \Vnear (\gamma))}.
\end{multline*}
By~\eqref{eq:prop-lower} in Proposition~\ref{prop:exp-sum}, we see that, given $\varepsilon>0$, we have a.s. 
\[
\sum_{\gamma\in\Gamma_N}e^{2 (-\Ifar (\gamma) + \Vnear (\gamma))}\gtrsim  e^{(2d(b)-\varepsilon)N}, 
\]
for an infinite sequence of $N$. 
Choosing $\varepsilon<d(b)-d$, we conclude that a.s. 
$$
\sum_{\gamma\in\Gamma}|F(\gamma)|^2e^{-\pi|\gamma|^2}=\infty,  
$$
arriving at a contradiction with Lemma~\ref{lem:sampling}~(a), and proving that
$ E(\Lambda(b))\ge d(b)-1 $. \qed

\subsection{$E(\Lambda(b))\le d(b)$}

Now take $d>d(b)$, take any polynomial $Q$ of degree $d$ with simple zeros in $\Lambda(b)$, and consider the entire function
\[
F(z)=\frac{z-\xi_0}{z}\frac{h(z)\sigma(z)}{Q(z)}.
\]
We will show that a.s. $F\in B$.

Take a polynomial $T$ of sufficiently large degree with $Z(T) \subset \Lambda(b)\setminus Z(Q) \subset Z(F)$ and consider the
entire function $G=F/T$. By the argument used in the proof of Lemma~\ref{lem:upper-excess}, $G\in B$. Then, by Lemma~\ref{lemma:factorization}, 
$G$ satisfies the a priori bound needed in Lemma~\ref{lem:sampling}~(b). Hence, $F=TG$ also satisfies such a bound.  
Furthermore, by Lemma~\ref{lemma:representation},
\[
\sum_{\gamma\in\Gamma}|F(\gamma)|^2e^{-\pi|\gamma|^2}
\lesssim\sum_{\gamma\in\Gamma}|\gamma|^{-2d}e^{2(-\Ifar (\gamma) + \Vnear (\gamma))}.
\]
There exists a positive integer $M$ such that for every large $N$, the annulus $\{e^N \le |z| \le e^{N+1}\}$ can be covered
by at most $M$ admissible disks $\mathscr D$. 

Choosing $\varepsilon<d-d(b)$ and applying~\eqref{eq:prop-upper} in Proposition~\ref{prop:exp-sum} and Borel--Cantelli, we conclude that the series
\[
\sum_{\gamma\in\Gamma}|F(\gamma)|^2e^{-\pi|\gamma|^2}
\]
converges a.s., which, by Lemma~\ref{lem:sampling}~(b), yields that $F\in B$. \qed

\medskip
Thus, for non-integer values of $d(b)$, $E(\Lambda(b))=\lfloor d(b)\rfloor$, while, for integer values of $d(b)$, we only get that
$ E(\Lambda(b))\in\{d(b)-1,d(b)\} $.
The function $d(b)$ takes the integer value $\ell$ for
\[
b=b_\ell:=\frac{\ell}{2\sqrt\pi},\qquad \ell\ge2.
\]

\subsection{$E(b_\ell)=\ell$}

To show this we repeat the same argument which we have already applied in Section~\ref{subsect:UB_for_E(b)}. 
The only difference is that to get the divergence of the series we need to use Proposition~\ref{prop:exp-sum} 
with the stronger lower bound~\eqref{eq:prop-critical}. This completes the proof of Theorem~1. \qed

\bigskip
\medskip
\noindent{A.B.: Institut de Math\'ematiques de Marseille,
Aix Marseille Universit\'e, CNRS, Marseille, France
\newline {\tt alexander.borichev@math.cnrs.fr}
\smallskip\newline\noindent M.S.:
School of Mathematics, Tel Aviv University, Tel Aviv, Israel
\newline {\tt sodin@tauex.tau.ac.il}
}

\end{document}